\documentclass[11pt]{article}
\usepackage[T1]{fontenc}
\usepackage{lmodern}
\usepackage[margin=1in]{geometry}
\usepackage{amsmath,amssymb,amsthm,mathtools}
\usepackage{mathrsfs}
\usepackage{booktabs,array}
\usepackage{enumitem}
\usepackage{microtype}
\usepackage{hyperref}
\hypersetup{
  colorlinks=true,
  linkcolor=blue,
  citecolor=blue,
  urlcolor=blue,
  pdftitle={Creation and Reversal of Physical Measures under Random Composition of Intermittent Maps},
  pdfkeywords={doubly intermittent maps, random dynamical systems, i.i.d. random compositions, physical measures, non-statistical dynamics, occupation times}
}
\allowdisplaybreaks[2]
\numberwithin{equation}{section}
\newtheorem{theorem}{Theorem}[section]
\newtheorem{lemma}[theorem]{Lemma}
\newtheorem{proposition}[theorem]{Proposition}
\newtheorem{corollary}[theorem]{Corollary}
\newtheorem{remark}[theorem]{Remark}
\newcommand{\Leb}{\operatorname{Leb}}
\newcommand{\weakstar}{\stackrel{*}{\longrightarrow}}
\newcommand{\PP}{\mathbb P}

\newcommand{\D}{\mathcal D}
\newcommand{\cP}{\mathcal P}
\newcommand{\cR}{\mathcal R}

\usepackage[numbers]{natbib}
\usepackage[pagewise]{lineno}\nolinenumbers
\title{Creation and Reversal of Physical Measures under Random Composition of Intermittent Maps}
\date{}
\author{
Mubarak Muhammad\\
\small School of Mathematical Sciences\\
\small Hebei Normal University, Shijiazhuang, Hebei Province, 050024 China.\\
\small \href{mailto:mubarak@hebtu.edu.cn}
{mubarak@hebtu.edu.cn}
}
\begin{document}
\maketitle
\begin{abstract}
We construct two pairs of piecewise-polynomial maps of $[-1,1]$ with indifferent fixed points at both endpoints and critical branches meeting at a discontinuity. For $s=4$ the empirical measures of each map fail to converge for Lebesgue-almost every initial point, whereas for $s=5$ both maps have physical measure $\delta_{-1}$ with full Lebesgue basin. For either pair, if we choose the maps independently with probabilities $p$ and $1-p$, the spatial physical measure is $\delta_1$ with full Lebesgue--Bernoulli basin for every $0<p<1$. Thus random composition creates a physical measure for $s=4$ and reverses the deterministic selection of $\delta_{-1}$ for $s=5$.

For each fixed $s$ and $p$, on a common set of full measure, the number $Q_\xi(N)$ of observations outside $(1-\xi,1]$ among the first $N$ iterates satisfies $Q_\xi(N)=N^{s/8+o(1)}$ simultaneously for all $0<\xi<2$. These observations are asymptotically concentrated at $-1$. For every Lipschitz observable $\varphi$ and every $0<\xi<2$ we obtain
\[
\frac{1}{Q_\xi(N)}\sum_{j=0}^{N-1}\bigl(\varphi(x_j)-\varphi(1)\bigr)
\longrightarrow \varphi(-1)-\varphi(1)
\]
on the same set. Thus, although the proportion of time spent near $-1$ tends to zero, it determines the leading correction to the time average whenever $\varphi(-1)\ne\varphi(1)$.
\end{abstract}

\noindent\textbf{Keywords.} Doubly intermittent maps; random dynamical systems; i.i.d. random compositions; physical measures; non-statistical dynamics; occupation times; inducing.

\section{Introduction}

Suppose that two maps of an interval have the same physical measure and that its basin has full Lebesgue measure for each map. If at every iteration we choose independently between the two maps, can we expect this measure still to describe the statistical behaviour of almost every orbit?

We give an example on $I=[-1,1]$ in which both maps fix the endpoints and the empirical measures of Lebesgue-almost every point converge to $\delta_{-1}$ under either map. As soon as we give both maps positive probability, however small one of these probabilities may be, the empirical measures converge almost surely to $\delta_1$. Both Dirac measures are invariant under every composition. It is the statistical behaviour of typical orbits that changes.

The two examples differ in the order $s$ of one of the critical branches of each map and in the adjoining pieces needed to match it. The example just described corresponds to $s=5$. For $s=4$, the empirical measures fail to converge for Lebesgue-almost every initial point under either map, whereas every nontrivial Bernoulli composition again selects $\delta_1$. We denote the two maps in each example by $f_A^{(s)}$ and $f_B^{(s)}$.

In the terminology of intermittency, the long periods which an orbit spends near a neutral fixed point correspond to laminar phases, separated by bursts of chaotic motion~\cite{PM80}. For related models see Grossmann and Horner~\cite{GH85} and Pikovsky~\cite{Pik91}. In our examples the two neutral fixed points correspond to two laminar states, and it is natural to consider the proportion of time spent in each. Choosing a map at each step amounts to switching at random between two sets of parameter values. For $s=5$ this reverses the preference of both maps for $-1$, and for $s=4$ it creates a preference for $1$. In both examples we can also say how much time is spent away from $1$. For Lebesgue-almost every initial point and Bernoulli-almost every sequence of maps, the number of iterates outside $(1-\xi,1]$ among the first $N$ is $N^{s/8+o(1)}$ simultaneously for all $0<\xi<2$. For every $\delta>0$, all but a vanishing proportion of these iterates lie within distance $\delta$ of $-1$.

To see how the order $s$ enters into this occupation law, consider an orbit which spends a long time near one of the fixed points. How close to the fixed point did the orbit come on entering its neighbourhood, and how rapidly does it move away? For a single map the two questions concern different branches of that map. Under random composition the branch which determines the entrance and those which govern the subsequent escape may belong to different maps.

\paragraph{Notation.}
Throughout the paper we denote by $m_I=\frac12\Leb|_I$ the normalized Lebesgue measure on $I$. Given a measurable map $f:I\to I$ and a point $x\in I$, we write
\[
 \mu_N^f(x)=\frac1N\sum_{j=0}^{N-1}\delta_{f^j(x)}
\]
for the empirical measure associated with the first $N$ iterates of $x$. If $\mu$ is an $f$-invariant probability measure, its basin is the set
\[
 \mathcal B_f(\mu)=\{x\in I:\mu_N^f(x)\weakstar\mu\},
\]
where convergence is understood in the weak-* topology, i.e.\ against every continuous function on $I$. We say that $\mu$ is a physical measure if its basin has positive Lebesgue measure and that it has full basin if $m_I(\mathcal B_f(\mu))=1$.

Of particular interest to us are maps for which the sequence $(\mu_N^f(x))_{N\geq1}$ fails to converge for Lebesgue-almost every $x\in I$. Following Coates and Luzzatto~\cite{CL24}, we call such maps \emph{non-statistical}.

\paragraph{Asymptotic notation.} For positive sequences $a_n,b_n$, or positive functions $a(\lambda),b(\lambda)$, we write $a\asymp b$ if $cb\le a\le Cb$ for all sufficiently large $n$ (or $\lambda$), for some constants $c,C>0$.

Each of our maps has two increasing branches separated by a discontinuity at $0$. The derivatives of both branches tend to zero as we approach the discontinuity. We first consider the motion near the endpoints and then use the orders of vanishing at $0$ to determine how often a long excursion occurs.

\subsection{Escape near a neutral endpoint}\label{subsec:escape}

Both endpoints of $I$ are indifferent fixed points of our maps, in the sense that the corresponding one-sided derivatives are equal to $1$. To describe the dynamics in a neighbourhood of these fixed points, we introduce the distance coordinates
\[
 u=1+x\quad\text{near }x=-1,
 \qquad
 u=1-x\quad\text{near }x=1.
\]
In either coordinate, the neutral endpoint corresponds to $u=0$. The local dynamics is described by the Pomeau--Manneville model \cite{PM80}
\[
 E(u)=u+bu^{1+\ell},\qquad b>0,\quad \ell\in\{1,2\},
\]
where $\ell$ is the neutral exponent, so that the order of contact with the diagonal is $1+\ell$. To estimate how long it takes to move away from the fixed point it is convenient to use $u^{-\ell}$ as a coordinate, since
\begin{align}
 u^{-\ell}-E(u)^{-\ell}
 &=u^{-\ell}\bigl[1-(1+bu^\ell)^{-\ell}\bigr]
 =\ell b+O(u^\ell).
 \label{eq:reciprocal-decrement}
\end{align}
Thus, as long as the orbit remains close to the fixed point, each iterate decreases $1/u$ in the quadratic case and $1/u^2$ in the cubic case by an almost constant amount.

We choose the coefficients so that the leading term is the same in the two cases. More precisely, with $c=1/100$ the endpoint maps have the form
\[
 E(u)=u+\frac{c}{\ell}u^{1+\ell}
\]
on the intervals specified in Section~\ref{sec:construct}. In particular, \eqref{eq:reciprocal-decrement} gives
\[
 \begin{aligned}
 E(u)=u+\frac{u^2}{100}
 &\quad\Longrightarrow\quad
 \frac1u-\frac1{E(u)}=\frac1{100}+O(u),\\
 E(u)=u+\frac{u^3}{200}
 &\quad\Longrightarrow\quad
 \frac1{u^2}-\frac1{E(u)^2}=\frac1{100}+O(u^2).
 \end{aligned}
\]
Take $a=1/4$ and $Y=[-a,a]$, so that the distance from either endpoint to $Y$ is $U=1-a=3/4$. For a fixed map $i\in\{A,B\}$ and endpoint $\varepsilon\in\{-,+\}$, write $E_{\varepsilon,i}$ for the map in the distance coordinate. The inverse level $r_n=E_{\varepsilon,i}^{-n}(U)$ is the initial distance from the endpoint at which an orbit takes exactly $n$ steps to reach the boundary of $Y$. The inverse is well defined by the strict monotonicity proved in Lemma~\ref{lem:endpoint}. For the prescribed germ, \cite[Proposition~3.4, (43) and (45)]{CLM23} gives
\[
 r_n\sim(cn)^{-1/\ell}.
\]
Only finitely many inverse iterates lie above the interval on which the indicated formula for $E$ holds, so they change the index in this asymptotic by a bounded amount.

\subsection{Critical entrance and excursion lengths}\label{subsec:entrance}

All four maps interchange $-a$ and $a$. We take the interval $Y$ bounded by this common period-two orbit as the base of our first-return map. Between consecutive visits to $Y$ an orbit can approach only one endpoint. We call this part of the orbit an excursion and write $m_Y=(2a)^{-1}\Leb|_Y$ for normalized Lebesgue measure on $Y$.

The two regions outside the base are
\[
 X_-=[-1,-a),\qquad X_+=(a,1].
\]
For each constituent map $f_i^{(s)}$, $i\in\{A,B\}$,
\[
 f_i^{(s)}(X_-)\subset X_-\cup Y,
 \qquad
 f_i^{(s)}(X_+)\subset X_+\cup Y.
\]
Thus an orbit which leaves $Y$ through one of the two regions can reach the other only by returning to $Y$.

The side of the discontinuity from which the orbit starts determines which endpoint it approaches. For $0<t\leq a$ we have
\[
 f_i^{(s)}(t)=-1+C_{-,i}^{(s)}(t),
 \qquad
 f_i^{(s)}(-t)=1-C_{+,i}^{(s)}(t).
\]
Here $C_{-,i}^{(s)}(t)$ and $C_{+,i}^{(s)}(t)$ are the distances of the images from $-1$ and $1$, respectively. At $t=0$ we use the continuous extension of each branch separately. We assign the value $f_i^{(s)}(0)=1$ to the map itself, as in Section~\ref{sec:construct}.

For fixed $s\in\{4,5\}$, the entrance functions are
\[
 C_{-,A}^{(s)}(t)=C_{-,B}^{(s)}(t)
   =U\left(\frac{t}{a}\right)^s,\qquad
 C_{+,A}^{(s)}(t)
   =U\left(\frac{t}{a}\right)^2,\qquad
 C_{+,B}^{(s)}(t)
   =U\left(\frac{t}{a}\right)^8,
 \qquad 0\leq t\leq a,
\]
where $U=3/4$. We index $C$ by the endpoint approached. In particular, a point just to the right of $0$ enters $X_-$ through the right branch and subsequently moves under left branches until it returns to $Y$. The roles of the branches are interchanged for a point just to the left of $0$.

Writing
\[
 C_{\varepsilon,i}^{(s)}(t)
 =U\left(\frac{t}{a}\right)^{\kappa_{\varepsilon,i}^{(s)}},
\]
the entrance orders associated with the two endpoints are
\begin{equation}\label{eq:entrance-exponents}
\kappa_{-,A}^{(s)}=\kappa_{-,B}^{(s)}=s,
\qquad
\kappa_{+,A}^{(s)}=2,
\qquad
\kappa_{+,B}^{(s)}=8.
\end{equation}
A larger entrance order sends points near the discontinuity much closer to the corresponding neutral endpoint.

For the neutral exponents, the construction gives
\[
 (\ell_{-,A},\ell_{+,A})=(1,2),
 \qquad
 (\ell_{-,B},\ell_{+,B})=(2,1).
\]
Thus the exponent vectors, ordered as $(\ell_-,\ell_+,k_+,k_-)$, are
\begin{equation}\label{eq:parameters}
 A_s=(1,2,s,2),\qquad
 B_s=(2,1,s,8),\qquad s\in\{4,5\},
 \end{equation}
where $\kappa_{-,i}=k_{+,i}$ and $\kappa_{+,i}=k_{-,i}$.

Fix one map and one endpoint with neutral exponent $\ell$ and entrance order $\kappa$. A point entering at distance $C(t)=U(t/a)^\kappa$, $0<t<a$, requires more than $n$ endpoint steps to return precisely when $C(t)<r_n$. Since $r_n\sim(cn)^{-1/\ell}$, the corresponding restriction on $t$ is, up to multiplicative constants,
\[
 C(t)\lesssim r_n,
 \qquad\text{or equivalently}\qquad
 t\lesssim n^{-1/(\ell\kappa)}.
\]
More precisely, the interval of such entrance coordinates has length $a(r_n/U)^{1/\kappa}$ and hence $m_Y$-mass $\tfrac12(r_n/U)^{1/\kappa}$. This gives the deterministic tail exponent $1/(\ell\kappa)$, cf.\ \cite[Propositions~3.4--3.5]{CLM23}.

In a random composition we can still make this calculation for each fixed sequence of maps used after entrance. The length of the interval now depends on that sequence, and it is its average over the future symbols that we shall have to estimate.

\subsection{The deterministic comparison}\label{subsec:deterministic-random}

For the deterministic maps, define
\[
 \beta_- =\ell_-k_+,\qquad \beta_+=\ell_+k_-,\qquad
 \beta=\max\{\beta_-,\beta_+\}.
\]
In the terminology of \cite{CL24}, $\beta_-$ and $\beta_+$ measure the stickiness of the two fixed points. The larger the parameter, the more slowly the corresponding excursion tail decays. For maps satisfying the hypotheses verified in Section~\ref{subsec:CLM}, Coates, Luzzatto and Muhammad \cite[Theorem~B]{CLM23} obtain a finite absolutely continuous invariant probability if and only if $\beta<1$.

For $\beta\geq1$, Coates and Luzzatto distinguish two cases. If $\beta_-\ne\beta_+$, the map belongs to $\mathfrak F_\pm$ and the Dirac measure at the stickier endpoint is a physical measure with full Lebesgue basin \cite[Theorem~2]{CL24}. If $\beta_-=\beta_+$, the map belongs to $\mathfrak F_*$ and the empirical measures fail to converge for Lebesgue-almost every initial point \cite[Theorem~3]{CL24}.

Our choice of exponents in \eqref{eq:parameters} gives
\[
(\beta_-(f_A^{(s)}),\beta_+(f_A^{(s)}))=(s,4),\qquad
(\beta_-(f_B^{(s)}),\beta_+(f_B^{(s)}))=(2s,8).
\]
The parameters of the second map are precisely twice those of the first. Thus the second map has a heavier excursion tail at each endpoint, yet the two maps have the same relative stickiness,
\[
\frac{\beta_-(f_A^{(s)})}{\beta_+(f_A^{(s)})}
=\frac{\beta_-(f_B^{(s)})}{\beta_+(f_B^{(s)})}
=\frac{s}{4}.
\]
For $s=4$ the endpoints are equally sticky for each map, while for $s=5$ both maps favour $-1$. In the latter case independent choices between the two maps reverse their common preference.

\subsection{Random compositions}\label{subsec:iid-mechanism}

Fix $p\in(0,1)$, put $q=1-p$, and define
\[
 \Omega=\{A,B\}^{\mathbb N_0},\qquad
 \mathbb P_p=\bigl(p\delta_A+(1-p)\delta_B\bigr)^{\mathbb N_0},\qquad
 M_p=m_Y\otimes\mathbb P_p.
\]
The coordinate $\omega_n$ specifies the map applied at time $n$, starting with $\omega_0$. We use $M_p$ as the reference probability on the base and write
\[
\mathbb E_p[Z]=\int_\Omega Z(\omega)\,d\mathbb P_p(\omega)
\]
for expectation over the symbols. At the start of an excursion the entrance symbol is independent of the subsequent symbols which determine the inverse level. The corresponding independence after a finite return history is made precise in Lemma~\ref{lem:fresh}.

Consider first an excursion towards $-1$ which starts with $B$. If we continued to apply $B$, the inverse level would be of order $n^{-1/2}$. Each subsequent occurrence of $A$, however, decreases $1/u$ by approximately $c$ while $u$ is small, whereas the decrement due to $B$ tends to zero with $u$. Since we expect about $pn$ occurrences of $A$ in $n$ steps, this suggests an inverse level of order $(cpn)^{-1}$. The entrance order is $s$ whichever map we start with, so we expect a tail of order $n^{-1/s}$.

At $1$ it is $B$ that gives the faster escape, and the same reasoning suggests an inverse level of order $(cqn)^{-1}$. Here the choice of the first symbol matters. Since the entrance orders of $A$ and $B$ are $2$ and $8$, respectively, the corresponding entrance intervals have lengths of order $n^{-1/2}$ and $n^{-1/8}$. In particular, however small $q>0$ may be, it is the entrance through $B$ which determines the positive excursion-tail exponent. We give the details in Section~\ref{sec:tails} and the precise asymptotics in Remark~\ref{rem:sharp-tails}.

For these two pairs, therefore, we can read off the effective parameters by taking the smaller neutral exponent and the larger entrance order at each endpoint,
\[
\Bigl(\min_i\ell_{-,i}\cdot\max_i\kappa_{-,i},\;
      \min_i\ell_{+,i}\cdot\max_i\kappa_{+,i}\Bigr)=(s,8),
\]
so the ratio falls from $s/4$ to $s/8$. For comparison we list the exponents $\alpha$ of the tails of order $n^{-\alpha}$.
\[
\begin{array}{c|c|c}\hline
\text{Dynamics}&\text{Towards }-1&\text{Towards }+1\\\hline
f_A^{(4)}&1/4&1/4\\
f_B^{(4)}&1/8&1/8\\
f_A^{(5)}&1/5&1/4\\
f_B^{(5)}&1/10&1/8\\
\text{IID mixture}&1/s&1/8\\\hline
\end{array}
\]
In the last row the positive tail is heavier for both values of $s$. The remaining question is how this comparison of individual excursions determines the proportion of time spent near each endpoint along a single orbit.

\subsection{Related work}\label{subsec:related}

For maps with a neutral fixed point and an unbounded derivative see \cite{CHMV10}, and for regularly varying tails see \cite{MS25}. We use the deterministic framework of Coates, Luzzatto and Muhammad \cite{CLM23} and the classification of Coates and Luzzatto \cite{CL24}. For the inducing scheme, the period-two orbit used by Coates, Melbourne and Talebi \cite{CMT26} is particularly convenient here since it is common to both maps.

The effect of the faster map on escape from a neutral fixed point already appears in the work of Bahsoun, Bose and Duan \cite{BBD14} on annealed correlation decay. Of particular relevance to us is the almost-sure asymptotic for random inverse levels obtained by Bahsoun and Bose \cite[Theorem~1.1]{BB16}, in which the probability of choosing the fastest map appears explicitly. In our examples the fastest map is different at the two endpoints. Moreover, even after we have found the inverse levels, we still have to take account of the branch through which the orbit entered. At $1$, for instance, the two possible entrances give different powers of the same inverse level.

Inducing has also been used to obtain almost-sure mixing rates for i.i.d.\ compositions of unimodal maps \cite{BBMD02,BBMD03}. For random compositions of L--S--V maps, Bose, Quas and Tanzi \cite{BQT21} allow the parameters to range over large intervals. They obtain an absolutely continuous stationary measure when parameters $\omega<1$ are sampled with positive probability, together with annealed correlation estimates and limit laws. For quenched decay and limit theorems see \cite{BBR19,NTV18,NPT21}. Closer to the geometry considered here, Muhammad and Ruziboev \cite{MR24} use random Young towers to prove quenched polynomial mixing for random Pikovsky and Grossmann--Horner maps.

Our interest is in which endpoint, if either, is selected by typical orbits and how much time is spent away from it. For distributional occupation-time laws in random dynamics see \cite{NNTY23}. Here we obtain an almost-sure exponent for the occupation count along individual orbits. The critical branches in our examples determine the depth of entrance into a neighbourhood of an indifferent fixed point. In the critical intermittency studied in \cite{HKRVZ22,KZ23} the mechanism involves a superattracting critical point and a repelling fixed point.

\subsection{Overview of the proof}\label{subsec:organization}

An orbit may spend a very long time near either endpoint. To compare the two contributions we first count excursions, postponing the passage to ordinary time until Section~\ref{sec:basin}. The construction in Section~\ref{sec:construct} gives us a simple derivative estimate which holds for either map and can therefore be multiplied along any sequence of branches. We use it in Section~\ref{sec:induce} to obtain uniform expansion of the first-return map, even for points entering arbitrarily close to a fixed point.

There is a difficulty in passing from the tails of individual excursions to estimates for their sums. The unused symbols are independent of the preceding symbols, but the point of return to $Y$ depends on the excursion just completed. Bounded distortion allows us to control its conditional distribution uniformly over all finite return histories (Section~\ref{sec:stationary}). Together with the tail estimates of Section~\ref{sec:tails}, this gives total excursion times of $k^{s+o(1)}$ near $-1$ and $k^{8+o(1)}$ near $1$ after $k$ returns (Section~\ref{sec:occupation}).

Since $s<8$, the positive excursions determine the elapsed time. By time $N$ we have therefore completed $N^{1/8+o(1)}$ returns, which suggests the exponent $s/8$ for the time spent away from $1$. In Section~\ref{sec:basin} we account for the possibly unfinished excursion and extend the estimates from $Y$ to almost every initial point. Estimating the sum of the distances from the nearer endpoint then gives the first-order approximation of Birkhoff sums.

\section{Main results}

Throughout the paper $s\in\{4,5\}$ is fixed. The exponent vectors of our two maps are given in \eqref{eq:parameters}.

In estimates denoted by $\asymp_p$, constants may depend on the fixed parameter $p$ and on other fixed parameters displayed in the estimate. We write $a_n=n^{b+o(1)}$ when, for every $\eta>0$, eventually $n^{b-\eta}\leq a_n\leq n^{b+\eta}$.

\subsection{Deterministic classification}

\begin{proposition}
\label{prop:deterministic-classification}
For each $i\in\{A,B\}$, the map $f_i^{(4)}$ is non-statistical, whereas $f_i^{(5)}$ admits $\delta_{-1}$ as a physical measure with full Lebesgue basin.
\end{proposition}

\begin{proof}
The verification of the hypotheses of the deterministic classification is given in Section~\ref{subsec:CLM}. The result follows from Corollary~\ref{cor:det}.
\end{proof}

\subsection{The IID random system}

We keep the same two maps and choose between them with the Bernoulli law $\PP_p$ of Section~\ref{subsec:iid-mechanism}.

For $0<p<1$, let $\sigma:\Omega\to\Omega$ be the left shift
\[
 \sigma(\omega_0,\omega_1,\omega_2,\ldots)
 =(\omega_1,\omega_2,\ldots).
\]
Thus $\omega_0$ is the first symbol used and $\sigma\omega$ records the subsequent choices.

For $(x,\omega)\in I\times\Omega$, define the random compositions
\[
 f_\omega^n=f_{\omega_{n-1}}^{(s)}\circ\cdots\circ f_{\omega_0}^{(s)}
 \quad(n\geq1),\qquad f_\omega^0=\mathrm{id},
 \qquad x_n=f_\omega^n(x),\quad n\geq0.
\]
The random empirical measures are
\[
 \mu_N(x,\omega)=\frac1N\sum_{j=0}^{N-1}\delta_{x_j}.
\]
For a probability measure $\mu$ on $I$, its spatial random basin is
\[
 \mathcal B_p(\mu)=\{(x,\omega)\in I\times\Omega:
 \mu_N(x,\omega)\weakstar\mu\}.
\]
We call $\mu$ a spatial physical measure for the IID system if this basin has positive $m_I\times\mathbb P_p$ measure. The measure $\delta_1$ is invariant under each constituent map.

We now return to the question raised in the introduction.
Despite the different deterministic behaviour of the two pairs
in Proposition~\ref{prop:deterministic-classification}, random
composition selects the same endpoint in both cases. For $s=4$
this amounts to the creation of a physical measure, and for $s=5$
to a reversal of the deterministic selection.
\begin{theorem}
\label{thm:random-selection}
For every $s\in\{4,5\}$ and every $p\in(0,1)$, there is a set
$E_{s,p}\subset I\times\Omega$ of full $m_I\times\mathbb P_p$ measure such that
\[
 \mu_N(x,\omega)\weakstar\delta_1
 \qquad\text{for every }(x,\omega)\in E_{s,p}.
\]
For $0<\xi<2$, define
\[
 Q_\xi(N)=\#\{0\leq j<N:x_j\notin(1-\xi,1]\}.
\]
Then, for every $(x,\omega)\in E_{s,p}$ and every $0<\xi<2$,
\[
 \lim_{N\to\infty}\frac{\log Q_\xi(N)}{\log N}=\frac{s}{8}.
\]
In particular, $\delta_1$ is the unique spatial physical measure for the IID system, and its basin has full $m_I\times\mathbb P_p$ measure.
\end{theorem}

Since $s<8$, the observations counted by $Q_\xi(N)$ have zero
asymptotic density. We can say more about these observations.
Their empirical measures converge to $\delta_{-1}$, and their
number gives the appropriate normalisation for the Birkhoff sums
of $\varphi-\varphi(1)$ over the whole orbit segment.

\begin{theorem}
\label{thm:birkhoff-approximation}
Let $s\in\{4,5\}$ and $0<p<1$. For every $(x,\omega)$ in the set $E_{s,p}$ of Theorem~\ref{thm:random-selection} and every $0<\xi<2$, the empirical measures of the observations outside $(1-\xi,1]$ satisfy
\[
\widetilde\mu_N^\xi
=\frac1{Q_\xi(N)}\sum_{\substack{0\leq j<N\\x_j\leq1-\xi}}\delta_{x_j}
\weakstar\delta_{-1}.
\]
Moreover, for every Lipschitz observable $\varphi:I\to\mathbb R$,
\[
\frac{1}{Q_\xi(N)}\sum_{j=0}^{N-1}
\bigl(\varphi(x_j)-\varphi(1)\bigr)
\longrightarrow \varphi(-1)-\varphi(1).
\]
Both limits hold on the same set simultaneously for all $0<\xi<2$ and all such $\varphi$.
\end{theorem}

When $\varphi(-1)\ne\varphi(1)$, the leading correction to $\varphi(1)$ in the time average is therefore $\frac{Q_\xi(N)}{N}\bigl(\varphi(-1)-\varphi(1)\bigr)$. In particular, by Theorem~\ref{thm:random-selection},
\[
\left|\frac1N\sum_{j=0}^{N-1}\varphi(x_j)-\varphi(1)\right|
=N^{s/8-1+o(1)}.
\]
We prove Theorem~\ref{thm:birkhoff-approximation} in Section~\ref{sec:basin}, where Proposition~\ref{prop:endpoint-approx} gives an explicit error bound.

Both maps fix $-1$, so that $\delta_{-1}$ is also stationary, although its spatial basin has measure zero. By Fubini's theorem, for $\PP_p$-almost every environment the above conclusions hold for Lebesgue-almost every initial point.

\medskip
\begin{center}
\small
\renewcommand{\arraystretch}{1.04}
\begin{tabular}{@{}l l@{}}
\toprule
Symbol & Meaning \\
\midrule
$j,\ k$ & Ordinary time and number of completed returns, respectively \\
$m_I,\ m_Y$ & Normalized Lebesgue measures on $I$ and $Y$, respectively \\
$\PP_p,\ M_p$ & Bernoulli law and reference probability $m_Y\otimes\PP_p$ \\
$\mathcal T_s,\ \widehat{\mathcal T}_s$ & Skew product and its first return to $Y\times\Omega$ \\
$\nu_{s,p}$ & Invariant probability for the induced system \\
$R,\ \tau_-,\ \tau_+$ & Return time and directional excursion lengths, $R=1+\tau_-+\tau_+$ \\
$S_k^-,\ S_k^+$ & Sums of the respective excursion lengths over $k$ cycles \\
$T_k,\ \mathcal N(N)$ & Time of the $k$th return and number of completed returns by time $N$ \\
$Q_\xi(N)$ & Number of observations $x_j\leq 1-\xi$ with $0\leq j<N$ \\
\bottomrule
\end{tabular}
\end{center}

\subsection{Skew-product formulation}

The random composition can also be represented as a deterministic system on the product space. Define
\[
 \mathcal T_s:I\times\Omega\longrightarrow I\times\Omega,
 \qquad
 \mathcal T_s(x,\omega)=\bigl(f_{\omega_0}^{(s)}(x),\sigma\omega\bigr).
\]
In particular, $\mathcal T_s^j(x,\omega)=(x_j,\sigma^j\omega)$.

The spatial conclusion also determines the joint empirical distribution of the point and the shifted environment.

\begin{corollary}
\label{cor:skew-product}
For every $s\in\{4,5\}$ and $p\in(0,1)$, for $m_I\times\mathbb P_p$-almost every $(x,\omega)$,
\begin{equation}\label{eq:full-main}
 \frac1N\sum_{j=0}^{N-1}
 \delta_{\mathcal T_s^j(x,\omega)}
 \weakstar\delta_1\otimes\mathbb P_p.
\end{equation}
\end{corollary}

\begin{proof}
For $m_I\times\mathbb P_p$-almost every $(x,\omega)$, Theorem~\ref{thm:random-selection} gives convergence of the spatial marginal of the joint empirical measures to $\delta_1$. By ergodicity of the Bernoulli shift, the environmental marginals converge to $\mathbb P_p$ for $\mathbb P_p$-almost every $\omega$: since $\Omega$ is compact metrizable, apply Birkhoff's theorem to a countable dense subset of $C(\Omega)$ and then use uniform approximation.

Fix $(x,\omega)$ for which both marginal convergences hold and let
\[
\Lambda_N=\frac1N\sum_{j=0}^{N-1}\delta_{\mathcal T_s^j(x,\omega)}.
\]
By compactness of $I\times\Omega$, the sequence $(\Lambda_N)$ is relatively compact in the weak-* topology. Any accumulation point $\Lambda$ has marginals $\delta_1$ and $\mathbb P_p$. In particular, $\Lambda$ is supported on $\{1\}\times\Omega$ and is therefore completely determined by its second marginal. Thus $\delta_1\otimes\mathbb P_p$ is the only accumulation point, so the whole sequence converges to it.
\end{proof}

\begin{remark}
\label{rem:endpoint-parameters}
The restriction $0<p<1$ is essential. At $p=1$, only $f_A^{(s)}$ is used, whereas at $p=0$, only $f_B^{(s)}$ is used. For $s=5$, both endpoint systems have physical measure $\delta_{-1}$, whereas every interior parameter produces $\delta_1$. For $s=4$, both endpoint systems are non-statistical, whereas every interior parameter produces a physical measure concentrated at $1$. 
\end{remark}

\section{Construction of the maps}\label{sec:construct}
The orders in \eqref{eq:parameters} prescribe the behaviour of our maps near $0$ and near the two fixed points, leaving some freedom in how we join these pieces. We use this freedom to make the first-return branches uniformly expanding for every choice of the maps during an excursion. For this purpose we require each endpoint map to satisfy
\[
E'(u)\geq E(u)/u.
\]
Multiplying these inequalities along an excursion gives a telescoping lower bound for the product of the derivatives, even when the map changes at each step. We shall see in Lemma~\ref{lem:expand} that this bound compensates for the small derivative at entrance. To obtain the inequality we write $E(u)=u(1+\int_0^u w(v)\,dv)$ with $w$ positive on $(0,U]$. Indeed,
\[
 E'(u)=1+\int_0^u w(v)\,dv+uw(u)=E(u)/u+uw(u)\ge E(u)/u.
\]
Near $0$ we take $w(u)=cu^{\ell-1}$ to obtain the prescribed neutral germ. At the other end of the interval we have to match the value and the first two derivatives of the adjacent power branch of order $j$. We do this in two steps. A term supported near $U$ allows us to prescribe $w(U)$ and $w'(U)$. Once these are fixed, we add a second term supported away from both ends to make $\int_0^U w(u)\,du=2/3$. This gives $E(U)=5/4$ without changing either $w(U)$ or $w'(U)$.

Put
\begin{equation}\label{eq:constants}
a=\frac14,\quad U=\frac34,\quad V=\frac54,\quad c=\frac1{100},\quad
\rho=\frac1{1000},\quad\iota=\frac15,\qquad Y=[-a,a].
\end{equation}
For the correction near $U$ we use the polynomial
\begin{equation}\label{eq:S}
S(t)=1-10t^3+15t^4-6t^5
\end{equation}
and its rescaling
\begin{equation}\label{eq:chi}
\chi_\rho(u)=\begin{cases}
0,&0\le u<U-\rho,\\
S((U-u)/\rho),&U-\rho\le u\le U.
\end{cases}
\end{equation}
For the separate integral correction, let $0<d<U-4\rho$, set $m_d=(d+U)/2$ and $e=U-2\rho$, and define
\begin{equation}\label{eq:phi}
\phi_d(u)=\begin{cases}
\displaystyle\frac{140(u-m_d)^3(e-u)^3}{(e-m_d)^7},&m_d\le u\le e,\\
0,&\text{otherwise}.
\end{cases}
\end{equation}
The nonnegative $C^2$ functions $\chi_\rho$ and $\phi_d$ have disjoint supports contained in $[U-\rho,U]$ and $[m_d,U-2\rho]$, respectively. In particular, changing the coefficient of $\phi_d$ leaves the value and derivatives at $U$ unchanged.
\begin{lemma}\label{lem:cutoff}
For the preceding definitions,
\begin{equation}\label{eq:cutoff-int}
\int_0^U\phi_d(u)\,du=1,\qquad
\int_0^U\chi_\rho(u)\,du=\frac\rho2,\qquad
\int_0^U(u-U)\chi_\rho(u)\,du=-\frac{\rho^2}{7}.
\end{equation}
The function $\phi_d$ and its first two derivatives vanish at the endpoints of its support; $\chi_\rho(U)=1$, $\chi_\rho'(U)=\chi_\rho''(U)=0$.
\end{lemma}
\begin{proof}
Since $S'(t)=-30t^2(1-t)^2$, the polynomial $S$ decreases from $1$ to $0$ on $[0,1]$. Its derivatives of orders one and two vanish at $0$ and $1$. Thus the extension in \eqref{eq:chi} is $C^2$ and nonnegative. Put $u=U-\rho t$; direct integration gives $\int_0^1S(t)\,dt=1/2$ and $\int_0^1tS(t)\,dt=1/7$, proving the last two identities. The change of variables $u=m_d+(e-m_d)t$ gives
\[
\int_{m_d}^e\phi_d(u)\,du
=140\int_0^1t^3(1-t)^3\,dt=1.
\]
The cubic factors give the claimed vanishing jets.
\end{proof}

We choose $W_j$ and $Z_j$ to be the required values of $w(U)$ and $w'(U)$. Subtracting the contributions of $cu^{\ell-1}$ gives $A_{\ell,j}$ and $B_{\ell,j}$, after which the integral condition determines $M_{\ell,j}$. For $\ell\in\{1,2\}$ and $j\in\{2,4,5,8\}$ this gives the rational coefficients
\begin{align}
W_j&=\frac{3j-5/3}{U},&
Z_j&=\frac{-12j(j-1)-2W_j}{U},\label{eq:WZ}\\
A_{\ell,j}&=W_j-cU^{\ell-1},&
B_{\ell,j}&=Z_j-c(\ell-1)U^{\ell-2},\label{eq:AB}\\
M_{\ell,j}&=\frac23-\frac{cU^\ell}{\ell}
-\rho\left(\frac{A_{\ell,j}}2-\frac{B_{\ell,j}\rho}{7}\right).\label{eq:M}
\end{align}
The three contributions combine in the profile
\begin{equation}\label{eq:w}
w_{\ell,j,d}(u)=cu^{\ell-1}+M_{\ell,j}\phi_d(u)
+\bigl(A_{\ell,j}+B_{\ell,j}(u-U)\bigr)\chi_\rho(u).
\end{equation}
Only six profiles are needed, since changing $s$ leaves both negative-endpoint profiles unchanged. We take
\begin{equation}\label{eq:assign}
\begin{aligned}
w_{-,A}^{(4)}=w_{-,A}^{(5)}&=w_{1,2,192/625},&
 w_{-,B}^{(4)}=w_{-,B}^{(5)}&=w_{2,8,192/625},\\
w_{+,A}^{(4)}&=w_{2,4,12/25},&
 w_{+,B}^{(4)}&=w_{1,4,49152/390625},\\
w_{+,A}^{(5)}&=w_{2,5,12/25},&
 w_{+,B}^{(5)}&=w_{1,5,49152/390625}.
\end{aligned}
\end{equation}
\begin{table}[ht]
\centering\small
\renewcommand{\arraystretch}{1.25}
\begin{tabular}{@{}c c c c >{\raggedright\arraybackslash}p{2.0cm} >{\raggedright\arraybackslash}p{2.4cm} >{\raggedright\arraybackslash}p{2.75cm}@{}}
\toprule
profile&$\ell$&$j$&$d$&$A_{\ell,j}$&$B_{\ell,j}$&$M_{\ell,j}$\\\midrule
$w_{-,A}^{(s)}$&$1$&$2$&$\frac{192}{625}$&$\frac{5191}{900}$&$-\frac{1280}{27}$&$\frac{24807233}{37800000}$\\
$w_{-,B}^{(s)}$&$2$&$8$&$\frac{192}{625}$&$\frac{107173}{3600}$&$-\frac{2633627}{2700}$&$\frac{6131440499}{9450000000}$\\
$w_{+,A}^{(4)}$&$2$&$4$&$\frac{12}{25}$&$\frac{49573}{3600}$&$-\frac{617627}{2700}$&$\frac{6208048499}{9450000000}$\\
$w_{+,B}^{(4)}$&$1$&$4$&$\frac{49152}{390625}$&$\frac{12391}{900}$&$-\frac{6176}{27}$&$\frac{123275269}{189000000}$\\
$w_{+,A}^{(5)}$&$2$&$5$&$\frac{12}{25}$&$\frac{63973}{3600}$&$-\frac{992027}{2700}$&$\frac{6188961299}{9450000000}$\\
$w_{+,B}^{(5)}$&$1$&$5$&$\frac{49152}{390625}$&$\frac{15991}{900}$&$-\frac{9920}{27}$&$\frac{4915741}{7560000}$\\\bottomrule
\end{tabular}
\caption{The six canonical endpoint profiles. All coefficients are exact rational numbers; $s=4,5$ in the two shared rows.}\label{tab:coeff}
\end{table}

Integrating the profile produces the endpoint map in distance coordinates. For fixed $s\in\{4,5\}$, $\varepsilon\in\{-,+\}$ and $i\in\{A,B\}$, take the profiles in \eqref{eq:assign} and define
\begin{equation}\label{eq:E}
h_{\varepsilon,i}(u)=\int_0^u w_{\varepsilon,i}(v)\,dv,
\qquad E_{\varepsilon,i}(u)=u(1+h_{\varepsilon,i}(u)),\quad 0\le u\le U.
\end{equation}
\begin{lemma}\label{lem:endpoint}
Every assigned profile is positive on $(0,U]$ and satisfies $\int_0^U w_{\varepsilon,i}=2/3$. For its assigned pair $(\ell,j)$,
\begin{equation}\label{eq:jets}
E(U)=V,\qquad E'(U)=3j,\qquad E''(U)=-12j(j-1).
\end{equation}
On the entire interval $[0,d]$ assigned to that profile,
\begin{equation}\label{eq:exactgerm}
E(u)=u+\frac{c}{\ell}u^{1+\ell}.
\end{equation}
Moreover $E'(u)\ge E(u)/u>1$ for $0<u\le U$.
\end{lemma}
\begin{proof}
The six exact coefficient rows in Table~\ref{tab:coeff} satisfy $M_{\ell,j}>0$, $A_{\ell,j}>0$, $B_{\ell,j}<0$. For $u\le U$,
$A_{\ell,j}+B_{\ell,j}(u-U)\ge A_{\ell,j}>0$; hence \eqref{eq:w}, nonnegativity of both cutoffs, and $c>0$ give $w(u)\ge cu^{\ell-1}>0$ for $u>0$. Integrating \eqref{eq:w}, and applying Lemma~\ref{lem:cutoff} and \eqref{eq:M}, yields
\[
\int_0^U w=\frac{cU^\ell}{\ell}+M_{\ell,j}
+\rho\left(\frac{A_{\ell,j}}2-\frac{B_{\ell,j}\rho}{7}\right)=\frac23.
\]
The supports of $\phi_d,\chi_\rho$ lie to the right of $d$; therefore $w(u)=cu^{\ell-1}$ on $[0,d]$, proving \eqref{eq:exactgerm}. At $u=U$ the bump vanishes with its derivative, while $\chi_\rho(U)=1$ and $\chi_\rho'(U)=0$. Hence
\[
w(U)=cU^{\ell-1}+A_{\ell,j}=W_j,\qquad
w'(U)=c(\ell-1)U^{\ell-2}+B_{\ell,j}=Z_j.
\]
Since $h(U)=2/3$,
\[
E(U)=U(1+2/3)=V,\quad E'(U)=5/3+UW_j=3j,\quad
E''(U)=2W_j+UZ_j=-12j(j-1).
\]
In particular, the two positive-endpoint profiles for $s=5$ have $j=5$, whence
$W_5=\frac{160}{9}$, $Z_5=-\frac{9920}{27}$, $E'(U)=15$ and $E''(U)=-240$.
Finally $E'(u)=1+h(u)+uw(u)\ge E(u)/u>1$.
\end{proof}

The central branches prescribe entrance near the opposite neutral endpoint: the right branch enters near $-1$ and the left near $+1$. Their distance-coordinate formulas are
\begin{equation}\label{eq:C}
C_{-,i}(t)=U(t/a)^{k_{+,i}},\qquad
C_{+,i}(t)=U(t/a)^{k_{-,i}},\qquad 0\le t\le a,
\end{equation}
where
\begin{equation}\label{eq:k}
k_{+,A}=k_{+,B}=s,\qquad k_{-,A}=2,\quad k_{-,B}=8.
\end{equation}
Observe that $j$ is the order of the branch which meets the endpoint piece at the gluing point. At $-a$ the profile $w_{-,i}$ meets the branch $C_{+,i}$ and hence uses $j=k_{-,i}$. At $a$ the profile $w_{+,i}$ meets $C_{-,i}$ and uses $j=k_{+,i}$.
The two expressions at each gluing point agree, so we can write the maps as follows.
\begin{equation}\label{eq:f}
f_i(x)=\begin{cases}
-1+E_{-,i}(1+x),&-1\le x\le -a,\\
1-C_{+,i}(-x),&-a\le x<0,\\
-1+C_{-,i}(x),&0<x\le a,\\
1-E_{+,i}(1-x),&a\le x\le1.
\end{cases}
\qquad f_i(0)=1.
\end{equation}
The entrance formulas in \eqref{eq:f} are interpreted through their continuous one-sided extensions at $0$. Let $f_{i,L}$ and $f_{i,R}$ denote the left and right branch extensions to $[-1,0]$ and $[0,1]$, respectively, so that $f_{i,L}(0)=1$ and $f_{i,R}(0)=-1$. Put $U_0^-=(-\iota,0]$ and $U_0^+=[0,\iota)$, and define $U_{-1}=f_{i,R}(U_0^+)$ and $U_{+1}=f_{i,L}(U_0^-)$. The globally assigned value remains $f_i(0)=1$; the point $0$ and its iterated preimages are excluded from almost-everywhere statements.

We check that the four pieces in \eqref{eq:f} give two full branches of the required regularity.

\begin{proposition}\label{prop:geometry}
For each fixed $s$, each $f_i=f_i^{(s)}$ is $C^2$ on the open half-intervals $(-1,0)$ and $(0,1)$, strictly increasing on each such half-interval, and maps each one bijectively onto $(-1,1)$. It has no fixed points other than $\pm1$, its neutral germs and critical entrance exponents are those of \eqref{eq:parameters}, and
\begin{equation}\label{eq:periodtwo}
f_i(-a)=a,\qquad f_i(a)=-a.
\end{equation}
The first and second derivatives match at $-a$ and $a$.
\end{proposition}
\begin{proof}
The endpoint map $E$ and each central power $C$ are strictly increasing with positive derivatives in their open domains. At $-a$, the values agree because $-1+E_-(U)=-1+V=a=1-C_+(a)$, and at $a$ because $-1+C_-(a)=-a=1-E_+(U)$. The derivatives at $-a$ are both $3k_{-,i}$; the second derivatives are both $-12k_{-,i}(k_{-,i}-1)$, by Lemma~\ref{lem:endpoint} and differentiation of $1-C_+(-x)$. At $a$ the first derivatives are both $3k_{+,i}$, and the second derivatives both $12k_{+,i}(k_{+,i}-1)$. Hence the gluing is $C^2$.

The ranges of the two strictly increasing half-branches are $(-1,1)$, using $E_\pm(0)=0$ and the one-sided limits at $0$. If $x\in(-1,-a)$, then $f_i(x)>x$ because $E_-(u)>u$; if $x\in(-a,0)$, then $f_i(x)\ge a>x$. Similarly, $f_i(x)<x$ for $x\in(0,1)$. Thus only the two endpoints are fixed. The exact neutral germs follow from \eqref{eq:exactgerm}, and the power entrances from \eqref{eq:C}.
\end{proof}

\subsection{Verification of the deterministic hypotheses}\label{subsec:CLM}
To apply the deterministic classification we verify (A0)--(A2) of \cite{CLM23} for each $f_i$. Proposition~\ref{prop:geometry} gives (A0). For (A1) we need the local formula at each fixed point to hold throughout the image of the corresponding critical neighbourhood. Since $U_0^-$ and $U_0^+$ meet at the discontinuity, we take their images under the respective one-sided extensions $f_{i,L}$ and $f_{i,R}$ defined after \eqref{eq:f}. In distance coordinates we obtain
\begin{align}
C_{-,i}(\iota)&=U(4/5)^s=\begin{cases}
\frac{192}{625},&s=4,\\[1mm]
\frac{768}{3125},&s=5,
\end{cases}\label{eq:entranceimage-}\\
C_{+,A}(\iota)&=U(4/5)^2=\frac{12}{25},\qquad
C_{+,B}(\iota)=U(4/5)^8=\frac{49152}{390625}.\label{eq:entranceimage+}
\end{align}
For $s=4$ the negative entrance image equals the negative cutoff $d=192/625$, whereas for $s=5$ it is smaller than that cutoff. The two positive entrance images equal their corresponding cutoffs $d$ for both values of $s$. Thus all four required local germs for each pair hold on the full endpoint images. In CLM notation $k_1=k_-$ and $k_2=k_+$, while $a_1=U/a^{k_-}$, $a_2=U/a^{k_+}$ and $b_\pm=c/\ell_\pm$. This verifies (A1).

For (A2), which requires expansion on the transition sets associated with the crossings, fix $i$, suppress $i$ in the notation, and put
\begin{equation}\label{eq:theta}
\theta_-=E_-^{-1}(1),\qquad \theta_+=E_+^{-1}(1).
\end{equation}
Since $h$ is increasing and $h(U)=2/3$,
\[
E(U/2)\le\frac U2\left(1+\frac23\right)=\frac58<1,
\quad\text{so}\quad\frac U2<\theta_\pm<U.
\]
We write $\Gamma_n^\pm$ and $\gamma_n^\pm$ for the crossing and transition sets denoted $\Delta_n^\pm$ and $\delta_n^\pm$, respectively, in CLM23. The initial crossing sets are
\begin{equation}\label{eq:Gamma0}
\Gamma_0^-=(-1+\theta_-,0),\qquad \Gamma_0^+=(0,1-\theta_+).
\end{equation}
Define $u_0=\theta_-$, $u_n=E_-^{-1}(u_{n-1})$ and $v_0=\theta_+$, $v_n=E_+^{-1}(v_{n-1})$. The sets of \cite[(5)]{CLM23} are
\begin{equation}\label{eq:Gamma-n}
\Gamma_n^-=(-1+u_n,-1+u_{n-1}),\qquad
\Gamma_n^+=(1-v_{n-1},1-v_n),\quad n\ge1.
\end{equation}
The transition sets $\gamma_n^\pm$ (denoted $\delta_n^\pm$ in CLM23) have, for $n=1$, the two portions
\begin{align}
\gamma_1^-&=(-1+\theta_-,-a)\ \cup\ \left(-a,-a(\theta_+/U)^{1/k_-}\right),\label{eq:gamma1-}\\
\gamma_1^+&=\left(a(\theta_-/U)^{1/k_+},a\right)\ \cup\ (a,1-\theta_+),\label{eq:gamma1+}
\end{align}
up to the single gluing points; for $n\ge2$ they are
\begin{align}
\gamma_n^-&=\left(-a(v_{n-2}/U)^{1/k_-},-a(v_{n-1}/U)^{1/k_-}\right),\label{eq:gamman-}\\
\gamma_n^+&=\left(a(u_{n-1}/U)^{1/k_+},a(u_{n-2}/U)^{1/k_+}\right).\label{eq:gamman+}
\end{align}
The finite crossing indices record when these inverse levels reach the critical-neighbourhood thresholds. The indices of \cite[(7)]{CLM23} correspond exactly to
\begin{equation}\label{eq:cutoffs}
n_-=\min\{n\ge2:v_{n-2}\le U(\iota/a)^{k_-}\},\qquad
n_+=\min\{n\ge2:u_{n-2}\le U(\iota/a)^{k_+}\}.
\end{equation}
Both sequences of inverse levels decrease to zero. Indeed, if either stayed above some $\delta>0$, the corresponding forward increments would be bounded below by the positive minimum of $E_\pm(u)-u$ on $[\delta,U]$. This would bound the number of steps to $\theta_\pm$ independently of the level. Thus both minima in \eqref{eq:cutoffs} are finite. In fact the expansion estimate below holds for all $n$, so we need no numerical bound on the crossing indices.

\begin{proposition}\label{prop:A2}
For both values $s\in\{4,5\}$, for either constituent map and every $n\ge1$, $(f_i^n)'(x)>4/3$ on $\gamma_n^-\cup\gamma_n^+$, including the gluing points by the matching derivative formulas. In particular, (A2) holds with $\lambda=4/3$ for the finite ranges $1\le n\le n_-$ and $1\le n\le n_+$ in \eqref{eq:cutoffs}.
\end{proposition}
\begin{proof}
At an endpoint, $E'(u)\ge E(u)/u$. On an endpoint portion of $\gamma_1^\pm$, $u>\theta_\pm$, so $E(u)>1$ and $E'(u)>1/U=4/3$. On a central portion, $C_K'(t)=3K(t/a)^{K-1}$, with $K\ge2$ and $t>a(\theta/U)^{1/K}$. Thus
\[
C_K'(t)>3K(\theta/U)^{(K-1)/K}>\frac{3K}{2}\ge3.
\]
For $n\ge2$, take $x\in\gamma_n^-$. Its first iterate enters the positive endpoint region at $u_0=C_+(-x)$, and its next $n-1$ endpoint iterates end at a coordinate $u_{n-1}>\theta_+$. Multiplying the one-step inequalities $E_+'(u)\ge E_+(u)/u$ along the excursion gives
\[
(f_i^n)'(x)\ge C_+'(-x)\frac{u_{n-1}}{u_0}
=\frac{k_-u_{n-1}}{-x}
>\frac{k_-\theta_+}{a}>\frac{3k_-}{2}\ge3.
\]
The argument for $\gamma_n^+$ is identical, with $k_+$ and $\theta_-$, and gives a lower bound greater than $3k_+/2\ge6$. At the two gluing points, the matched derivatives equal $3k_-$ or $3k_+$ and are also greater than $4/3$. Thus all the transition derivatives are larger than $4/3$; in particular the finite ranges required in (A2) are covered.
\end{proof}

The verification of (A0)--(A2) places all four maps in the class $\widehat{\mathfrak F}$ of \cite[Section~2.2, (8)]{CL24}. In our notation the parameters $\beta^-$ and $\beta^+$ of that paper are given by
$\beta_-=\beta^-=\ell_1k_2=\ell_-k_+$ and $\beta_+=\beta^+=\ell_2k_1=\ell_+k_-$. Substituting the exponents from \eqref{eq:parameters} gives
\begin{equation}\label{eq:betas}
\begin{array}{c|cc}
&\beta_-&\beta_+\\ \hline
f_A^{(4)}&4&4\\ f_B^{(4)}&8&8\\
f_A^{(5)}&5&4\\ f_B^{(5)}&10&8
\end{array}
\end{equation}
Thus both $s=4$ maps belong to the balanced class $\mathfrak F_*$, with $\max\{\beta_-,\beta_+\}\ge1$ and $\beta_-=\beta_+$. Both $s=5$ maps belong to the unbalanced class $\mathfrak F_{\pm}$, since $\max\{\beta_-,\beta_+\}\ge1$ and $\beta_->\beta_+$.
\begin{corollary}\label{cor:det}
For $s=4$, each constituent $f_i^{(4)}$ is non-statistical: its empirical measures fail to converge for Lebesgue-almost every initial point. For $s=5$, both maps admit a physical measure $\delta_{-1}$ whose basin has full Lebesgue measure.
\end{corollary}
\begin{proof}
The hypotheses (A0)--(A2) of~\cite{CLM23} were verified above with the same central neighbourhood $\iota=1/5$ for both values of $s$. In the $s=4$ case, the two maps lie in $\mathfrak F_*$, and the nonconvergence conclusion follows from~\cite[Theorem~3]{CL24}. In the $s=5$ case, the two maps lie in $\mathfrak F_\pm$ with $\beta_->\beta_+$, so~\cite[Theorem~2(1)]{CL24} gives the full-basin physical measure $\delta_{-1}$.
\end{proof}

\section{The induced map}\label{sec:induce}
Consider two orbits which leave $Y$ through the same branch and return after the same number of steps. The maps used between these visits may be different, in which case the two return branches need not have the same domain. We therefore specify the whole word used up to the return, distinguishing its first symbol from those used near the fixed point.

Fix $s\in\{4,5\}$ and $0<p<1$, and suppress superscripts $(s)$ on maps and endpoint coordinates. We use the spaces and reference probability defined in Section~\ref{subsec:iid-mechanism}. The first-return time is
\begin{equation}\label{eq:R}
R(x,\omega)=\min\{n\ge1:f_\omega^n(x)\in Y\},\qquad
\widehat{\mathcal T}_s=\mathcal T_s^R.
\end{equation}
For an excursion towards endpoint $\varepsilon\in\{-,+\}$, put $\varsigma_-=-1$ and $\varsigma_+=1$. The coordinate $u=1-\varsigma_\varepsilon x$ measures distance from that endpoint. The entrance point $x\in Y$ has opposite sign; write $t=-\varsigma_\varepsilon x\in(0,a)$. The \emph{entrance symbol} $i_0=\omega_0$ determines the entrance branch, while the subsequent symbols $i_1,\dots,i_m$ determine the endpoint iterations up to the return. Set $\kappa=\kappa_{\varepsilon,i_0}$, with the entrance orders as in Section~\ref{subsec:entrance}. The entrance coordinate is $u_0=C_{\varepsilon,i_0}(t)$ and the forward endpoint orbit satisfies $u_j=E_{\varepsilon,i_j}(u_{j-1})$ for $j\ge1$, as long as the orbit remains outside $Y$.

For a finite endpoint word $\mathbf i=(i_1,\ldots,i_m)$, write
\[
\Phi_0=\mathrm{id},\qquad
\Phi_j=E_{\varepsilon,i_j}\circ\cdots\circ E_{\varepsilon,i_1},
\quad 1\le j\le m.
\]
Thus $\Phi_j$ describes the endpoint evolution during the first $j$ iterations. Define
\begin{equation}\label{eq:rnword}
r_0^{\mathbf i}=U,\qquad
r_j^{\mathbf i}=\Phi_j^{-1}(U)
=E_{\varepsilon,i_1}^{-1}\circ\cdots\circ
E_{\varepsilon,i_j}^{-1}(U),\quad 1\le j\le m.
\end{equation}
Each inverse branch $E_{\varepsilon,i}^{-1}$ is defined on
$[0,V]$. An orbit starting at distance $r_j^{\mathbf i}$
from the fixed point reaches the nearer boundary of $Y$ after
$j$ endpoint iterations. Thus, by monotonicity, the initial
distances for which the orbit first returns to the interior
of $Y$ at the $m$th endpoint iteration are precisely those
in the interval
\[
 (r_m^{\mathbf i},r_{m-1}^{\mathbf i}).
\]
Taking the preimage of this interval under the entrance branch
gives the corresponding interval of initial points in $Y$,
\begin{equation}\label{eq:domains}
D_{\varepsilon,(i_0,\ldots,i_m)}
=-\varsigma_\varepsilon C_{\varepsilon,i_0}^{-1}
\big((r_m^{\mathbf i},r_{m-1}^{\mathbf i})\big)\subset Y.
\end{equation}
We associate to this domain the symbol-prefix cylinder $[i_0\ldots i_m]\subset\Omega$. The product atom $D_{\varepsilon,(i_0,\ldots,i_m)}\times[i_0\ldots i_m]$ thus records both the initial points and the entire sequence of symbols used before their return.

On the return atom corresponding to an excursion towards endpoint $\varepsilon$, with $m$ endpoint iterations after the entrance step, define the directional excursion lengths by
\[
\tau_\varepsilon=m,\qquad \tau_{-\varepsilon}=0.
\]
Thus $\tau_-$ and $\tau_+$ are constant on return atoms, and on every such atom
\[
R=1+\tau_-+\tau_+.
\]

The observation in $Y$ at the start of the cycle accounts for the extra unit in $R$.

\begin{proposition}\label{prop:partition}
Up to $M_p$-null boundaries, the above atoms form an exhaustive countable first-return partition $\cP$ of $Y\times\Omega$. On each atom,
\begin{equation}\label{eq:return-index}
R=m+1=1+\tau_-+\tau_+,
\end{equation}
where exactly one of the directional endpoint-iteration lengths $\tau_-,\tau_+$ equals $m$ and the other is zero. The induced spatial return branch $F_{\varepsilon,\mathbf i}=f_{i_m}\circ\cdots\circ f_{i_0}$ maps its open domain $D_{\varepsilon,(i_0,\ldots,i_m)}$ $C^2$-diffeomorphically onto $\operatorname{int}(Y)=(-a,a)$, and extends to a $C^2$ diffeomorphism between the closures of these intervals. Its inverse (extended to $Y$) is
\begin{equation}\label{eq:inversebranch}
g_{\varepsilon,(i_0,\ldots,i_m)}(y)
=-\varsigma_\varepsilon C_{\varepsilon,i_0}^{-1}
\left(E_{\varepsilon,i_1}^{-1}\circ\cdots\circ E_{\varepsilon,i_m}^{-1}(1-\varsigma_\varepsilon y)\right).
\end{equation}
\end{proposition}
\begin{proof}
For a fixed infinite future word $(i_1,i_2,\ldots)$, each $r_{j+1}$ is strictly less than $r_j$, since $E_{\varepsilon,i}^{-1}(U)<U$ and every earlier inverse is increasing. Also $r_j\downarrow0$: otherwise $r_j\ge\delta>0$ for arbitrarily large $j$, whereas the forward endpoint orbit from $r_j$ to $U$ must increase at every step by at least
\[
\min_{i}\min_{u\in[\delta,U]}(E_{\varepsilon,i}(u)-u)>0,
\]
which bounds the number of steps independently of $j$, a contradiction. Thus the intervals $(r_m,r_{m-1})$, $m\ge1$, partition $(0,U)$ up to endpoints. By the definition of $r_j$ in terms of the chronological compositions $\Phi_j$, and by the common endpoint value $E_{\varepsilon,i}(U)=V$, we have the exact threshold identities
\begin{equation}\label{eq:stopping-thresholds}
\Phi_m(r_m)=U,\qquad
\Phi_{m-1}(r_{m-1})=U,\qquad
\Phi_m(r_{m-1})=V.
\end{equation}
For $u_0\in(r_m,r_{m-1})$, strict monotonicity gives $\Phi_{m-1}(u_0)<U$ and hence $\Phi_j(u_0)<U$ for all $0\le j<m$, because each endpoint iterate increases the coordinate while it remains in $(0,U)$. The same monotonicity and \eqref{eq:stopping-thresholds} give $U<\Phi_m(u_0)<V$. Thus the first $m-1$ endpoint iterates are outside $Y$, and the $m$th endpoint iterate is the first in $\operatorname{int}(Y)$. Since the entrance step uses the symbol $i_0$, the first return occurs exactly at $R=m+1$.

Notice that, since $r_m^{\mathbf i}>0$, the closure of each return interval is bounded away from the discontinuity at $0$. Thus the entrance branch and the subsequent endpoint maps are $C^2$ with nonvanishing derivatives on the respective closed intervals. It follows from \eqref{eq:stopping-thresholds} that each return branch extends to a $C^2$ diffeomorphism onto $Y$. Writing $u_m=1-\varsigma_\varepsilon y$ and solving for the initial point gives \eqref{eq:inversebranch}. Finally, since there are only countably many finite words, the union of the corresponding boundary sets has zero $M_p$-measure.
\end{proof}

The difficulty here is that the derivative of the entrance
branch tends to zero as we approach the discontinuity.
On the other hand, the closer the image is to the fixed point,
the greater the expansion required to return to $Y$.
The inequality $E'(u)\geq E(u)/u$ allows us to compare the
two effects directly.

\begin{lemma}\label{lem:expand}
Every return branch satisfies
\begin{equation}\label{eq:expansion}
\inf_{x\in D_{\varepsilon,(i_0,\ldots,i_m)}}|F_{\varepsilon,\mathbf i}'(x)|\ge\frac{\kappa_{\varepsilon,i_0} U}{a}=3\kappa_{\varepsilon,i_0}\ge6.
\end{equation}
\end{lemma}
\begin{proof}
For a point of the branch, write $u_0=C_{\varepsilon,i_0}(t)=U(t/a)^\kappa$, and $u_j=E_{\varepsilon,i_j}(u_{j-1})$. Lemma~\ref{lem:endpoint} gives $E_{\varepsilon,i_j}'(u_{j-1})\ge u_j/u_{j-1}$. Hence
\[
|F'(x)|=C_{\varepsilon,i_0}'(t)\prod_{j=1}^mE_{\varepsilon,i_j}'(u_{j-1})
\ge \frac{\kappa_{\varepsilon,i_0} u_0}{t}\frac{u_m}{u_0}
=\frac{\kappa_{\varepsilon,i_0} u_m}{t}\ge\frac{\kappa_{\varepsilon,i_0} U}{a}.
\]
\end{proof}

\subsection{Distortion estimates}\label{subsec:distortion}
For a single return we need a distortion estimate which does not deteriorate as the excursion gets longer. Once we have this, the contraction of inverse branches in Lemma~\ref{lem:expand} allows us to sum the contributions of successive returns. Put
\begin{equation}\label{eq:L_s}
L_s=\max_{\varepsilon,i}\sup_{0<u\le U}
\left|1+\frac{uw_{\varepsilon,i}'(u)}{w_{\varepsilon,i}(u)}\right|.
\end{equation}
Finiteness follows from the exact germ. On $(0,d]$, for the $d$ assigned to each profile in Table~\ref{tab:coeff}, we have $w(u)=cu^{\ell-1}$ and hence
\[
1+\frac{uw'(u)}{w(u)}=\ell\in\{1,2\}.
\]
On the compact interval $[d,U]$, the numerator is continuous and $w(u)\ge c d^{\ell-1}>0$ (with the obvious interpretation for $\ell=1$). There are only six assigned profiles, so the maximum in \eqref{eq:L_s} is finite for each $s$.

\begin{lemma}\label{lem:logdist}
For every mixed return inverse branch $g$, 
\begin{equation}\label{eq:onedist}
\sup_{y\in Y}\left|\frac{d}{dy}\log|g'(y)|\right|\le\frac{1+L_s}{U}.
\end{equation}
\end{lemma}
\begin{proof}
To obtain a distortion bound independent of the length of the endpoint word, we differentiate the logarithm of the return derivative with respect to the terminal logarithmic coordinate. In these coordinates, the one-step expansion factors combine through a telescoping identity. Write $E_j=E_{\varepsilon,i_j}$, $h_j=h_{\varepsilon,i_j}(u_{j-1})$, $w_j=w_{\varepsilon,i_j}(u_{j-1})$ and $z_j=\log u_j$. Define
\[
\begin{aligned}
a_j&=\frac{u_{j-1}w_j}{1+h_j},
&\lambda_j&=\frac{dz_j}{dz_{j-1}}=1+a_j,\\
G_j&=1+\frac{u_{j-1}w_{\varepsilon,i_j}'(u_{j-1})}{w_j},
&\Pi_j&=\prod_{r=j}^m\lambda_r,\qquad \Pi_{m+1}=1.
\end{aligned}
\]
The exact logarithmic derivative is
\begin{equation}\label{eq:dlambda}
\frac{d}{dz_{j-1}}\log\lambda_j
=\frac{a_j}{\lambda_j}(G_j-a_j).
\end{equation}
The factor $dz_{j-1}/dz_m=1/\Pi_j$ transfers differentiation to the terminal coordinate. Because $\lambda_j=1+a_j$, the resulting weights telescope:
\begin{equation}\label{eq:telescope}
\sum_{j=1}^m\frac{a_j}{\Pi_j}
=\sum_{j=1}^m\left(\frac1{\lambda_{j+1}\cdots\lambda_m}-\frac1{\lambda_j\cdots\lambda_m}\right)
=1-\frac1{\Pi_1}.
\end{equation}
The derivative of the return map is
\[
|F'(x)|=\frac{\kappa_{\varepsilon,i_0} u_m}{t}\prod_{j=1}^m\lambda_j,
\qquad u_0=U(t/a)^\kappa.
\]
Consequently
\[
\log|F'|=\mathrm{constant}+z_m-\frac{z_0}{\kappa}+\sum_{j=1}^m\log\lambda_j.
\]
Differentiating with respect to the terminal coordinate $z_m$ gives
\[
\frac{d}{dz_m}\log|F'|
=1-\frac1{\kappa \Pi_1}+
\sum_{j=1}^m\frac{a_j}{\Pi_j}\frac{G_j-a_j}{\lambda_j}.
\]
Since $L_s\ge1$, $|G_j|\le L_s$ and $a_j\ge0$,
\[
\left|\frac{G_j-a_j}{\lambda_j}\right|
\le\frac{L_s+a_j}{1+a_j}\le L_s.
\]
Since every entrance exponent satisfies $\kappa\geq2$ and each $\lambda_j=1+a_j\geq1$, we have $\Pi_1\geq1$ and hence $1-1/(\kappa\Pi_1)\in[0,1]$. Using \eqref{eq:telescope}, we obtain directly
\[
\left|\frac{d}{dz_m}\log|F'|\right|
\le 1+L_s\sum_{j=1}^m\frac{a_j}{\Pi_j}=1+L_s\left(1-\frac1{\Pi_1}\right)\le1+L_s.
\]
As $u_m=1-\varsigma_\varepsilon y\ge U$ for $y\in Y$, we have $|dz_m/dy|\le 1/U$. Since $\log|g'(y)|=-\log|F'(g(y))|$, differentiation with respect to the terminal coordinate $z_m$ changes only the sign. The chain rule now proves \eqref{eq:onedist}.
\end{proof}

\begin{proposition}\label{prop:distort}
For every inverse branch $g_C$ of an $n$-fold induced cylinder,
\begin{equation}\label{eq:K_s}
\frac{\sup_Y|g_C'|}{\inf_Y|g_C'|}\le e^{K_s},
\qquad K_s=\frac45(1+L_s).
\end{equation}
\end{proposition}
\begin{proof}
By Lemma~\ref{lem:expand}, each one-return inverse branch contracts by at most $1/6$. Differentiating the logarithm of an $n$-fold inverse composition, Lemma~\ref{lem:logdist} and the chain rule bound successive terms by $(1+L_s)/U$ times $1,6^{-1},\ldots,6^{-(n-1)}$. Since $|Y|=2a=1/2$ and $U=3/4$, the resulting geometric factor is $\frac65|Y|/U=4/5$. Thus for $y,y'\in Y$,
\[
\left|\log\frac{|g_C'(y)|}{|g_C'(y')|}\right|
\le\frac{1+L_s}{U}|y-y'|\sum_{j=0}^{n-1}6^{-j}
\leq\frac65\frac{1+L_s}{U}|Y|
=\frac65\frac{1+L_s}{3/4}\cdot\frac12
=\frac45(1+L_s).
\]

\end{proof}

\section{The induced invariant measure and conditional estimates}\label{sec:stationary}
At each return to $Y$ we know the law of the unused symbols. We also need to control the distribution of the return point given the branches already followed. We first construct an invariant probability for the induced map and then show that, conditional on any positive-measure cylinder of $m$ returns, the distribution after these returns is comparable to the invariant probability, with constants independent of the cylinder and of $m$.

Let $\mathfrak C$ denote the countable stopping-branch family of Section~\ref{sec:induce}. For $C\in\mathfrak C$, write $D_C$ for its spatial domain, $g_C:Y\to\overline{D_C}$ for its $C^2$ inverse-branch extension, and $P_C=\PP_p([i_0\ldots i_m])$ for the probability of the finite word associated with the branch. We retain the $s$-dependence in $L_s$, $K_s$, $h_{s,p}$ and $\nu_{s,p}$. Relative to $m_Y$, the annealed transfer operator is
\begin{equation}\label{eq:operator}
\cR v(y)=\sum_{C\in\mathfrak C}P_C|g_C'(y)|v(g_C(y)).
\end{equation}
Here ``annealed'' means that we average over the finite words used before return.

Since there are countably many branches, we first check that the series in \eqref{eq:operator} defines a continuous function and preserves total mass.
\begin{lemma}\label{lem:summability}
The series \eqref{eq:operator} converges uniformly and absolutely for $v\in C(Y)$; it preserves the integral with respect to $m_Y$. The analogous statements hold for every iterate $\cR^n$.
\end{lemma}
\begin{proof}
For $M_p$-almost every $(x,\omega)$, there is exactly one stopping atom containing $(x,\omega)$. By Fubini's theorem, this gives the pointwise partition identity
\begin{equation}\label{eq:partition-normalization}
\sum_{C\in\mathfrak C}P_C\mathbf 1_{D_C}(x)=1
\qquad\text{for }m_Y\text{-almost every }x.
\end{equation}
Integrating \eqref{eq:partition-normalization} yields
\[
\sum_{C\in\mathfrak C}P_Cm_Y(D_C)=1.
\]
Since each branch is full and has distortion at most $e^{K_s}$,
$\sup_Y|g_C'|\le e^{K_s}\int_Y|g_C'|\,dm_Y=e^{K_s} m_Y(D_C)$. Hence
\[
\sum_CP_C\sup_Y|g_C'|\le e^{K_s},
\]
proving uniform absolute convergence. By branchwise change of variables and the partition identity,
\[
\int_Y\cR v\,dm_Y=\sum_CP_C\int_{D_C}v\,dm_Y=\int_Yv\,dm_Y.
\]
A cylinder of $n$ returns is again a full branch, its weight is the Bernoulli probability of the symbols used during those returns, and Proposition~\ref{prop:distort} gives the same distortion bound. The proof therefore applies to $\cR^n$.
\end{proof}

Since the distortion bound is independent of the number of returns, the densities $\cR^n1$ are uniformly bounded above and away from zero. We obtain an invariant density by taking Cesàro averages.
\begin{proposition}\label{prop:h}
There exists a continuous density $h_{s,p}$ with
\begin{equation}\label{eq:h}
\cR h_{s,p}=h_{s,p},\qquad \int_Yh_{s,p}\,dm_Y=1,\qquad e^{-K_s}\le h_{s,p}\le e^{K_s}.
\end{equation}
\end{proposition}
\begin{proof}
By Proposition~\ref{prop:distort}, $\cR^n1(y)/\cR^n1(y')\le e^{K_s}$ for all $y,y'$. As $\int\cR^n1=1$,
\begin{equation}\label{eq:R1bound}
e^{-K_s}\le\cR^n1(y)\le e^{K_s},\quad n\ge0.
\end{equation}
In addition, the proof of Proposition~\ref{prop:distort} yields for every inverse $n$-cylinder
\[
\left|\frac{d}{dy}\log|g_C'(y)|\right|
\le\frac65\frac{1+L_s}{U}=:D_0.
\]
Uniform convergence of the weighted derivative series, using Lemma~\ref{lem:summability}, gives $|\frac d{dy}\cR^n1|\le D_0e^{K_s}$. Thus $\{\cR^n1\}_{n\ge0}$ is uniformly bounded and equi-Lipschitz. The Ces\`aro averages $h_N=N^{-1}\sum_{j=0}^{N-1}\cR^j1$ admit a uniformly convergent subsequence by Arzel\`a--Ascoli. Call its limit $h_{s,p}$. It satisfies the bounds and normalization in \eqref{eq:h}. Finally
\[
\cR h_N-h_N=\frac{\cR^N1-1}{N}\longrightarrow0
\]
uniformly, by \eqref{eq:R1bound}. As $\cR:C(Y)\to C(Y)$ is bounded, passage to the limit yields $\cR h_{s,p}=h_{s,p}$.
\end{proof}

The density $h_{s,p}$ obtained in Proposition~\ref{prop:h} defines a probability measure on $Y\times\Omega$ by
\[
\nu_{s,p}=h_{s,p}M_p=h_{s,p}m_Y\otimes\PP_p.
\]
An important consequence of the Bernoulli assumption is that, upon returning to $Y$, the symbols which have yet to be used are distributed according to the original Bernoulli law.

\begin{lemma}\label{lem:fresh}
Let $C=D_C\times[\mathbf i]$ be a stopping atom with $\nu_{s,p}(C)>0$, where $\mathbf i=(i_0,\ldots,i_m)$ is the full stopping word. Under $\nu_{s,p}(\,\cdot\mid C)$, the sequence $\sigma^{m+1}\omega$ has law $\PP_p$ and is independent of the initial spatial coordinate $x$. The same holds after any finite number of returns, conditional on a return cylinder of positive measure, with $m+1$ replaced by the total length of the concatenated word.
\end{lemma}
\begin{proof}
The point to observe is that membership in $C$ is completely determined by the initial point $x$ and the first $m+1$ symbols of $\omega$. Thus, for any measurable $A\subset Y$ and any cylinder $H\subset\Omega$, the product structure of $\nu_{s,p}$ and the independence of the symbols give
\[
\begin{aligned}
\nu_{s,p}\bigl(C\cap(A\times\sigma^{-(m+1)}H)\bigr)
=\left(\int_{A\cap D_C}h_{s,p}\,dm_Y\right)
\PP_p\bigl([\mathbf i]\cap\sigma^{-(m+1)}H\bigr)
=\nu_{s,p}\bigl(C\cap(A\times\Omega)\bigr)\PP_p(H).
\end{aligned}
\]
For fixed $A$, both sides are finite measures in $H$. Since the cylinders form a $\pi$-system generating the product $\sigma$-algebra on $\Omega$, the identity holds for every measurable $H$. Dividing by $\nu_{s,p}(C)$ proves the first assertion.

A finite return cylinder again has the form $D_C\times[\mathbf i]$, where $\mathbf i$ is now the concatenation of the stopping words and $D_C$ consists of the initial points following the prescribed branches. The same calculation therefore applies. On each such cylinder the return point is a function of $x$ alone, so it too is independent of the unused symbols under the conditional law.
\end{proof}

The point at which the orbit returns to $Y$ depends on the preceding excursion, so Lemma~\ref{lem:fresh} alone gives no independence of successive excursion lengths. The estimate we shall use instead comes from applying bounded distortion to the inverse branch of the entire return cylinder.
\begin{proposition}\label{prop:minor}
The induced skew product $\widehat{\mathcal T}_s$ preserves
\begin{equation}\label{eq:nu}
\nu_{s,p}=h_{s,p}m_Y\otimes\PP_p.
\end{equation}
For every positive-$\nu_{s,p}$ atom $C$ of the $m$-return cylinder partition and every measurable $B\subset Y\times\Omega$,
\begin{equation}\label{eq:minor}
e^{-4K_s}\nu_{s,p}(B)
\le\nu_{s,p}(\widehat{\mathcal T}_s^{-m}B\mid C)
\le e^{4K_s}\nu_{s,p}(B).
\end{equation}
In particular, after conditioning on any positive-measure finite return cylinder, the probability of a subsequent excursion of length greater than $n$ is bounded below by $e^{-4K_s}$ times its stationary probability, uniformly in the cylinder and in $n$. We use this estimate in Section~\ref{sec:occupation}.
\end{proposition}
\begin{proof}
For a bounded measurable $\Phi$ on $Y\times\Omega$, splitting according to the first stopping word, using Lemma~\ref{lem:fresh}, then changing variables on its spatial branch, gives
\[
\int\Phi\circ\widehat{\mathcal T}_s\,d\nu_{s,p}
=\int_Y\int_\Omega\Phi(y,\eta)\cR h_{s,p}(y)\,d\PP_p(\eta)\,dm_Y(y)
=\int\Phi\,d\nu_{s,p}.
\]
For an $m$-cylinder $C$ whose inverse spatial branch is $g_C$, the conditional density of the return point relative to $m_Y$ is
\[
\varrho_C(y)=\frac{h_{s,p}(g_C(y))|g_C'(y)|}
{\int_Yh_{s,p}(g_C(z))|g_C'(z)|\,dm_Y(z)}.
\]
The remaining symbols have independent law $\PP_p$. By \eqref{eq:h} and \eqref{eq:K_s}, the ratio of the supremum of the numerator to its infimum is at most $e^{3K_s}$. Since $m_Y$ is normalized and $\int_Y\varrho_C\,dm_Y=1$, the same ratio estimate gives
\[
e^{-3K_s}\le\varrho_C(y)\le e^{3K_s}.
\]
The invariant density satisfies $e^{-K_s}\le h_{s,p}\le e^{K_s}$. Consequently
\[
e^{-4K_s}h_{s,p}(y)\le\varrho_C(y)\le e^{4K_s}h_{s,p}(y).
\]
The remaining symbols have law $\PP_p$ under this conditional distribution. Integrating over $B$ proves \eqref{eq:minor}.
\end{proof}
\section{Estimates on excursion times}\label{sec:tails}

Fix the symbols used after entrance. To find the set of initial points giving an excursion of more than $n$ steps we first pull the boundary of $Y$ back through these $n$ maps and then through the entrance branch. We keep the two operations separate since the first uses $\omega_1,\ldots,\omega_n$, while the second uses only $\omega_0$.

For the future symbols $\omega_1,\omega_2,\ldots$, define the random inverse levels
\begin{equation}\label{eq:randomr}
r_n^\varepsilon(\omega)
=E_{\varepsilon,\omega_1}^{-1}\circ\cdots\circ E_{\varepsilon,\omega_n}^{-1}(U),
\qquad r_0^\varepsilon=U.
\end{equation}
For a fixed terminal level $n$, put $u_n^{(n)}=U$ and
\[
u_j^{(n)}=E_{\varepsilon,\omega_{j+1}}^{-1}(u_{j+1}^{(n)}),
\qquad 0\leq j<n.
\]
Then $u_0^{(n)}=r_n^\varepsilon$, and the coordinates satisfy
$u_{j+1}^{(n)}=E_{\varepsilon,\omega_{j+1}}(u_j^{(n)})$. Thus $u_j^{(n)}$ is the endpoint distance at the $j$th step of the forward endpoint orbit that starts at $r_n^\varepsilon$ and reaches $U$ at step $n$. The superscript $(n)$ is retained because the intermediate levels form a triangular array: changing the terminal level changes the entire backward reconstruction.

The forward iteration is nonlinear in the distance coordinate. In the reciprocal coordinate $1/u$, however, each step contributes an additive decrement. Define this decrement by
\begin{equation}\label{eq:reciprocal-increment}
\Delta_{\varepsilon,i}(u)
=\frac1u-\frac1{E_{\varepsilon,i}(u)}
=\frac{E_{\varepsilon,i}(u)-u}{uE_{\varepsilon,i}(u)},
\qquad 0<u\leq U.
\end{equation}
The exact endpoint germs established in Lemma~\ref{lem:endpoint} give
\begin{align}
\Delta_{-,A}(u)&=\frac1{100}+O(u),&
\Delta_{-,B}(u)&=\frac1{200}u+O(u^2),\label{eq:reciprocal-increment-left}\\
\Delta_{+,A}(u)&=\frac1{200}u+O(u^2),&
\Delta_{+,B}(u)&=\frac1{100}+O(u).\label{eq:reciprocal-increment-right}
\end{align}
Thus $A$ has a positive limiting decrement at the negative endpoint, while $B$ has a positive limiting decrement at the positive endpoint. The other symbol at each endpoint has decrement tending to zero.
\begin{lemma}\label{lem:reciprocal-increments}
For each $\varepsilon\in\{-,+\}$ and $i\in\{A,B\}$, the function
$\Delta_{\varepsilon,i}$ extends continuously to $[0,U]$, with
\[
\Delta_{-,A}(0)=\Delta_{+,B}(0)=\frac1{100},
\qquad
\Delta_{-,B}(0)=\Delta_{+,A}(0)=0.
\]
Moreover, for each fixed $s\in\{4,5\}$ there is a finite constant $M_s$ such that
\begin{equation}\label{eq:reciprocal-uniform-bound}
0\leq\Delta_{\varepsilon,i}(u)\leq M_s
\qquad(\varepsilon\in\{-,+\},\ i\in\{A,B\},\ 0\leq u\leq U).
\end{equation}
For the fastest symbol at each endpoint, namely
\[
i_-^*=A,\qquad i_+^*=B,
\]
the constants
\begin{equation}\label{eq:fast-global}
d_\varepsilon^*
=\min_{0\leq u\leq U}\Delta_{\varepsilon,i_\varepsilon^*}(u)
\end{equation}
satisfy $d_\varepsilon^*>0$.
\end{lemma}
\begin{proof}
The expansions in \eqref{eq:reciprocal-increment-left}--\eqref{eq:reciprocal-increment-right} give the stated limits at zero. For $u>0$, the endpoint maps satisfy $E_{\varepsilon,i}(u)>u$, so every reciprocal decrement is strictly positive. The continuous extensions are therefore nonnegative on the compact interval $[0,U]$, and their finite maximum gives $M_s<\infty$. For the fastest symbols, the limiting value at zero is $1/100$, while the decrement is strictly positive at every $u>0$. Its continuous minimum on $[0,U]$ is consequently positive. This proves both $M_s<\infty$ and $d_\varepsilon^*>0$.
\end{proof}

Along the forward endpoint orbit, the step selected by $\omega_{j+1}$ satisfies
$1/u_j^{(n)}-1/u_{j+1}^{(n)}=\Delta_{\varepsilon,\omega_{j+1}}(u_j^{(n)})$. Summing these identities from $j=0$ to $n-1$ cancels the intermediate reciprocal levels. Since $u_0^{(n)}=r_n^\varepsilon$ and $u_n^{(n)}=U$, the resulting telescope is
\begin{equation}\label{eq:recipsum}
\frac1{r_n^\varepsilon(\omega)}
=\frac1U+
\sum_{j=0}^{n-1}
\Delta_{\varepsilon,\omega_{j+1}}(u_j^{(n)}).
\end{equation}

For a lower bound on $r_n^\varepsilon$ it suffices to bound every decrement from above. In the opposite direction, even if we discard all the decrements due to the slower map, each occurrence of the faster map contributes at least a fixed positive amount to the sum in \eqref{eq:recipsum}. This is where the frequency of that map enters the estimate.

\begin{proposition}\label{prop:level-moments}
Fix $s\in\{4,5\}$ and $p\in(0,1)$, and put
\[
\pi_-=p,\qquad \pi_+=q=1-p.
\]
For every $\gamma>0$ there are constants
$0<c_{s,p,\gamma}\leq C_{s,p,\gamma}<\infty$ such that, for every integer $n\geq1$ and each $\varepsilon\in\{-,+\}$,
\begin{equation}\label{eq:moment-comparison}
c_{s,p,\gamma}n^{-\gamma}
\leq
\mathbb E_p\bigl[(r_n^\varepsilon)^\gamma\bigr]
\leq
C_{s,p,\gamma}n^{-\gamma}.
\end{equation}
\end{proposition}
\begin{proof}
For each $\varepsilon$, let $N_\varepsilon^*(n)$ count occurrences of the fastest symbol $i_\varepsilon^*$ among $\omega_1,\ldots,\omega_n$. The identity \eqref{eq:recipsum} and Lemma~\ref{lem:reciprocal-increments} give, for every future word,
\begin{equation}\label{eq:two-sided-reciprocal}
U^{-1}+d_\varepsilon^*N_\varepsilon^*(n)
\leq\frac1{r_n^\varepsilon}
\leq U^{-1}+M_sn.
\end{equation}

The right-hand inequality gives the deterministic lower bound
\[
r_n^\varepsilon\geq(U^{-1}+M_sn)^{-1}
\geq(U^{-1}+M_s)^{-1}n^{-1},
\]
which proves the lower moment estimate.

For the upper moment estimate, put
\[
G_n^\varepsilon=
\left\{N_\varepsilon^*(n)\geq\frac{\pi_\varepsilon n}{2}\right\}.
\]
On $G_n^\varepsilon$, the left-hand inequality in \eqref{eq:two-sided-reciprocal} gives
\[
r_n^\varepsilon\leq\frac{2}{d_\varepsilon^*\pi_\varepsilon n}.
\]
Since $N_\varepsilon^*(n)$ is binomial with parameters $n$ and $\pi_\varepsilon$, the Chernoff bound gives
\[
\mathbb P_p((G_n^\varepsilon)^c)
\leq e^{-\pi_\varepsilon n/8}.
\]
Using $r_n^\varepsilon\leq U$ on the exceptional event, we conclude that
\[
\mathbb E_p[(r_n^\varepsilon)^\gamma]
\leq\left(\frac{2}{d_\varepsilon^*\pi_\varepsilon n}\right)^\gamma
+U^\gamma e^{-\pi_\varepsilon n/8}
\leq C_{s,p,\gamma}n^{-\gamma},
\qquad n\geq1.
\]
Together with the deterministic lower moment bound, this proves \eqref{eq:moment-comparison}.
\end{proof}

The power of $r_n^\varepsilon$ which occurs on pulling back through the entrance branch is the reciprocal of its order. At the positive endpoint we must therefore keep track of two different moments of the same inverse level.

\begin{proposition}\label{prop:tails}
For each integer $n\geq0$ and $\varepsilon\in\{-,+\}$, let $t=|x|=-\varsigma_\varepsilon x\in(0,a)$ denote the distance from zero of the entrance point $x$ in the half of $Y$ that maps towards endpoint $\varepsilon$. The entrance symbol $\omega_0$ determines the initial endpoint distance through
$u_0=C_{\varepsilon,\omega_0}(t)=U(t/a)^{\kappa_{\varepsilon,\omega_0}}$, while $r_n^\varepsilon$ is determined by the subsequent symbols. Since the entrance and endpoint maps are increasing, the condition that the excursion lasts more than $n$ endpoint iterations is exactly the threshold condition below, modulo partition boundaries:
\begin{equation}\label{eq:tauevent}
\{\tau_\varepsilon>n\}
=
\left\{0<t<a\left(\frac{r_n^\varepsilon}{U}\right)^{1/\kappa_{\varepsilon,\omega_0}}\right\}.
\end{equation}
Under the reference probability $M_p$ defined in Section~\ref{subsec:iid-mechanism}, there are positive constants depending on $s,p$ such that, for every integer $n\geq1$,
\begin{equation}\label{eq:reference-tail-comparison}
M_p(\tau_->n)\asymp_p n^{-1/s},
\qquad
M_p(\tau_+>n)\asymp_p n^{-1/8}.
\end{equation}
\end{proposition}
\begin{proof}
For a fixed future word, the initial endpoint distances producing more than $n$ endpoint iterates form $(0,r_n^\varepsilon)$. The entrance symbol $\omega_0$ is independent of the future symbols $(\omega_1,\omega_2,\ldots)$ determining $r_n^\varepsilon$. Each entrance half of $Y$ has normalized $m_Y$-mass $1/2$; summing over the entrance symbol and averaging over the independent future suffix therefore gives
\begin{equation}\label{eq:exact-tail}
M_p(\tau_\varepsilon>n)
=\frac12\sum_{i=A,B}\pi_iU^{-1/\kappa_{\varepsilon,i}}
\mathbb E_p\!\left[(r_n^\varepsilon)^{1/\kappa_{\varepsilon,i}}\right],
\qquad \pi_A=p,\quad\pi_B=q.
\end{equation}
At the negative endpoint, both entrance exponents equal $s$, and hence
\[
M_p(\tau_->n)
=\frac12U^{-1/s}\mathbb E_p[(r_n^-)^{1/s}]
\asymp_p n^{-1/s}
\]
by Proposition~\ref{prop:level-moments}. At the positive endpoint,
\[
M_p(\tau_+>n)
=\frac12\left[
 pU^{-1/2}\mathbb E_p[(r_n^+)^{1/2}]
+qU^{-1/8}\mathbb E_p[(r_n^+)^{1/8}]
\right].
\]
The upper moment estimates bound this expression by
$C_{s,p}(n^{-1/2}+n^{-1/8})\leq C'_{s,p}n^{-1/8}$.
For the lower bound, the $B$-entrance term alone and the lower moment
estimate with $\gamma=1/8$ give $c_{s,p}n^{-1/8}$; here $c_{s,p}>0$
because $q>0$. This proves \eqref{eq:reference-tail-comparison}.
\end{proof}

\subsection{Transfer to the stationary induced law}

By Proposition~\ref{prop:h},
\[
\nu_{s,p}=h_{s,p}M_p,
\qquad e^{-K_s}\leq h_{s,p}\leq e^{K_s}.
\]
Consequently, for every measurable event $A\subset Y\times\Omega$,
\begin{equation}\label{eq:density-comparison}
e^{-K_s}M_p(A)
\leq\nu_{s,p}(A)
\leq e^{K_s}M_p(A).
\end{equation}
Applying \eqref{eq:density-comparison} to the two excursion events gives
\begin{equation}\label{eq:stationary-tail-comparison}
\nu_{s,p}(\tau_->n)\asymp_p n^{-1/s},
\qquad
\nu_{s,p}(\tau_+>n)\asymp_p n^{-1/8},
\quad n\geq1.
\end{equation}
\begin{remark}\label{rem:sharp-tails}
The two-sided bounds in \eqref{eq:stationary-tail-comparison} suffice for the occupation law. To see more precisely how the probabilities of the two maps enter the tails, we record the asymptotic equivalents. The almost-sure inverse-level limit is the two-endpoint counterpart of the fastest-map preimage asymptotic in \cite[Theorem~1.1]{BB16}. Put $\pi_-=p$ and $\pi_+=q$. For each $\varepsilon\in\{-,+\}$,
\[
n r_n^\varepsilon(\omega)\longrightarrow(c\pi_\varepsilon)^{-1}
\quad\mathbb P_p\text{-almost surely},
\qquad
n^\gamma\mathbb E_p\!\left[(r_n^\varepsilon)^\gamma\right]
\longrightarrow(c\pi_\varepsilon)^{-\gamma}
\quad\text{for every }\gamma>0.
\]
Consequently, the reference-measure tails have the equivalents
\[
M_p(\tau_->n)\sim
\frac12(cUp)^{-1/s}n^{-1/s},
\qquad
M_p(\tau_+>n)\sim
\frac12(cU)^{-1/8}q^{7/8}n^{-1/8}.
\]
Since $h_{s,p}$ is continuous on $Y$, the corresponding stationary tails satisfy
\[
\nu_{s,p}(\tau_->n)\sim
\frac{h_{s,p}(0)}2(cUp)^{-1/s}n^{-1/s},
\qquad
\nu_{s,p}(\tau_+>n)\sim
\frac{h_{s,p}(0)}2(cU)^{-1/8}q^{7/8}n^{-1/8}.
\]

\smallskip
\noindent\emph{Proof sketch.}
Fix $\delta\in(0,U)$. Along the triangular forward orbit
$u_0^{(n)},\ldots,u_n^{(n)}$, the coordinates increase. Since the finite family of endpoint maps has a uniformly positive increment on $[\delta,U]$, at most $C_\delta$ of these coordinates can lie in $[\delta,U]$, where $C_\delta$ is independent of $n$ and the word. For $u<\delta$, the decrement of the map with neutral exponent $1$ is $c+O(\delta)$, while that of the other map is $O(\delta)$. It follows from \eqref{eq:recipsum} that
\[
\left|
\sum_{j=0}^{n-1}
\Delta_{\varepsilon,\omega_{j+1}}\bigl(u_j^{(n)}\bigr)
-cN_\varepsilon^*(n)
\right|
\leq \epsilon_\delta n+C_\delta,
\qquad \epsilon_\delta\longrightarrow0
\quad(\delta\downarrow0).
\]
The strong law gives $N_\varepsilon^*(n)/n\to\pi_\varepsilon$. Dividing \eqref{eq:recipsum} by $n$ and then letting $\delta\downarrow0$ proves the almost-sure inverse-level limit.

To pass to moments we restrict first to the event
$G_n^\varepsilon=\{N_\varepsilon^*(n)\geq\pi_\varepsilon n/2\}$.
On this event, $nr_n^\varepsilon\leq2/(d_\varepsilon^*\pi_\varepsilon)$, while the Chernoff estimate gives
\[
\mathbb P_p((G_n^\varepsilon)^c)
\leq e^{-\pi_\varepsilon n/8}.
\]
We may therefore apply dominated convergence to $(nr_n^\varepsilon)^\gamma\mathbf1_{G_n^\varepsilon}$, since the strong law gives $\mathbf1_{G_n^\varepsilon}\to1$ almost surely. The contribution from the complement satisfies
\[
n^\gamma\mathbb E_p\!\left[
(r_n^\varepsilon)^\gamma\mathbf1_{(G_n^\varepsilon)^c}
\right]
\leq (Un)^\gamma e^{-\pi_\varepsilon n/8}\longrightarrow0.
\]
Substitution in \eqref{eq:exact-tail} gives the reference-measure equivalents. The factor $q^{7/8}$ in the positive tail has two origins. The order-eight branch is chosen with probability $q$, and taking the eighth root of the inverse level contributes a factor $q^{-1/8}$. The other entrance contributes only a term of order $n^{-1/2}$.

To obtain the corresponding asymptotics for the stationary measure, observe that on $G_n^\varepsilon$ the entrance intervals shrink to $0$ uniformly in the choice of the future symbols. By continuity of $h_{s,p}$, we therefore have $h_{s,p}(x)=h_{s,p}(0)+o(1)$ uniformly for $x$ in these intervals. Since $h_{s,p}$ is bounded and the probability of $(G_n^\varepsilon)^c$ decays exponentially, the contribution from the complement is negligible. This gives the additional factor $h_{s,p}(0)$ in both asymptotic formulas.
\end{remark}

\section{Sums of excursion times}\label{sec:occupation}

For the upper estimate on a sum of excursion lengths we can work with a sufficiently small power of the length. This power is integrable, and Birkhoff's theorem gives all we need, even without ergodicity. For the lower estimate we bound the probability that a whole block of returns contains no excursion longer than a prescribed threshold.

For independent, identically distributed excursion lengths, the probability that none of $N$ excursions exceeds a threshold would be the $N$th power of the probability that a single excursion stays below or at that threshold. For our purposes an upper bound of this form suffices, with the probability of exceeding the threshold multiplied by a fixed factor $c_0\in(0,1]$. We obtain it from the lower inequality in \eqref{eq:minor}, using the fact that the length of an excursion is constant on each return atom.

We give the argument for a general observable $X$ which is constant on the atoms of a countable partition. For a tail of order $\lambda^{-1/b}$ the corresponding exponent for the sums will be $b$, which in our application takes the values $s$ and $8$.

\begin{lemma}\label{lem:avoid}
Let $(Z,\nu,F)$ be a probability-preserving system with a countable
measurable partition $\mathcal P$. Suppose that for every $m\geq1$,
every positive-measure $m$-cylinder $C$ of $\mathcal P$, and every
measurable $B\subset Z$,
\begin{equation}\label{eq:avoidance-minorization}
\nu(F^{-m}B\mid C)\geq c_0\nu(B),
\qquad 0<c_0\leq1.
\end{equation}
If $X:Z\to[0,\infty)$ is $\mathcal P$-measurable, define, for a
threshold $\lambda>0$,
\begin{equation}\label{eq:avoidance-event}
\mathscr V_N(\lambda)
=\bigcap_{j=0}^{N-1}F^{-j}\{X\leq\lambda\}.
\end{equation}
Then, for every integer $N\geq1$,
\begin{equation}\label{eq:avoidance-bound}
\nu(\mathscr V_N(\lambda))
\leq\exp\bigl(-c_0N\nu(X>\lambda)\bigr).
\end{equation}
\end{lemma}
\begin{proof}
Since $X$ is $\mathcal P$-measurable, $\mathscr V_N(\lambda)$ is a
union, modulo null sets, of $N$-cylinders. For each positive-measure
such cylinder $C\subset\mathscr V_N(\lambda)$, the minorization
\eqref{eq:avoidance-minorization} gives
\[
\nu(C\cap F^{-N}\{X>\lambda\})
\geq c_0\nu(X>\lambda)\nu(C).
\]
Summing over these cylinders and subtracting from
$\nu(\mathscr V_N(\lambda))$ yields
\[
\nu(\mathscr V_{N+1}(\lambda))
\leq\bigl(1-c_0\nu(X>\lambda)\bigr)
\nu(\mathscr V_N(\lambda)).
\]
For $N=1$, $\nu(\mathscr V_1(\lambda))=1-\nu(X>\lambda)
\leq1-c_0\nu(X>\lambda)$. Induction and $1-t\leq e^{-t}$
prove \eqref{eq:avoidance-bound}. \end{proof}

\begin{lemma}\label{lem:sum-exponent}
Let $(Z,\nu,F,\mathcal P)$ satisfy the hypotheses of
Lemma~\ref{lem:avoid}, and suppose that for some $b>1$,
\begin{equation}\label{eq:excursion-tail-comparison}
\nu(X>\lambda)\asymp\lambda^{-1/b}
\qquad(\lambda\to\infty),
\end{equation}
where $X:Z\to[0,\infty)$ is $\mathcal P$-measurable. (For the integer-valued excursion lengths used below, it suffices to check the comparison at integer thresholds.)

Set
\[
S_k(X)=\sum_{j=0}^{k-1}X\circ F^j.
\]
\begin{enumerate}[label=\textup{(\alph*)},leftmargin=2em]
\item \emph{Upper sum bound.} For every $0<\gamma<1/b$,
\begin{equation}\label{eq:excursion-sum-upper}
S_k(X)=O_z(k^{1/\gamma})
\end{equation}
almost surely.
\item \emph{Lower sum bound.} For every $0<b'<b$,
\begin{equation}\label{eq:excursion-sum-lower}
S_k(X)\geq\frac{k^{b'}}{2^{b'}}
\end{equation}
eventually, almost surely.
\end{enumerate}
Together these estimates give
\begin{equation}\label{eq:excursion-sum-exponent}
S_k(X)=k^{b+o(1)}
\qquad\nu\text{-almost surely}.
\end{equation}
The conclusions hold simultaneously for all admissible $\gamma$ and
$b'$ on one full-$\nu$-measure set.
\end{lemma}
\begin{proof}
\noindent\emph{Upper bound.}
The tail-integral formula gives $X^\gamma\in L^1(\nu)$ whenever
$0<\gamma<1/b$. Since $b>1$, we have $\gamma<1$, and hence
\[
S_k(X)^\gamma
\leq\sum_{j=0}^{k-1}(X^\gamma\circ F^j).
\]
Writing $\mathcal I_F$ for the $F$-invariant sigma-algebra, and using
that $F$ preserves $\nu$, Birkhoff's theorem gives
\[
\frac1k\sum_{j=0}^{k-1}(X^\gamma\circ F^j)
\longrightarrow
\mathbb E_\nu(X^\gamma\mid\mathcal I_F)<\infty
\quad\text{almost surely}.
\]
Thus the sum on the right is $O_z(k)$, proving
\eqref{eq:excursion-sum-upper}.

\smallskip
\noindent\emph{Lower bound.}
Fix $b'\in(0,b)$ and put
\[
\mathcal J_m=[2^m,2^{m+1})\cap\mathbb N,
\qquad \lambda_m=2^{b'(m+1)}.
\]
The lower tail bound gives $c_1>0$ such that
$\nu(X>\lambda_m)\geq c_1\lambda_m^{-1/b}$ for all sufficiently large $m$.
The avoidance event on $\mathcal J_m$ is
$F^{-2^m}\mathscr V_{2^m}(\lambda_m)$. By invariance of $\nu$, it has
the same measure as the initial-block event, so Lemma~\ref{lem:avoid}
gives
\[
\begin{aligned}
\nu\left(\max_{j\in\mathcal J_m}X\circ F^j\leq \lambda_m\right)
&\leq\exp\left(-c_0\,2^m\nu(X>\lambda_m)\right)\\
&\leq\exp\left(-c_0c_1\,2^m \lambda_m^{-1/b}\right).
\end{aligned}
\]
The exponent is explicitly
\[
2^m \lambda_m^{-1/b}
=2^{-b'/b}2^{m(1-b'/b)}.
\]
Since $0<b'<b$, the resulting bounds
$\exp(-c' 2^{m(1-b'/b)})$, with
$c'=c_0c_1 2^{-b'/b}>0$, are summable. Borel--Cantelli implies
that every sufficiently large block $\mathcal J_m$ contains an
index $j$ with $X(F^jz)>\lambda_m$.

For any sufficiently large $k$, choose $m$ so that
$2^{m+1}\leq k<2^{m+2}$. Then $\mathcal J_m$ is contained in
$\{0,\ldots,k-1\}$, and its large excursion is one of the summands
of $S_k(X)$. Since $k<2^{m+2}$,
\[
S_k(X)>\lambda_m=2^{b'(m+1)}
>\frac{k^{b'}}{2^{b'}}.
\]
This proves \eqref{eq:excursion-sum-lower}.

Choose countable sequences $\gamma_j\uparrow1/b$ and
$b_j'\uparrow b$, and intersect the corresponding full-measure
sets. For any admissible $\gamma$ or $b'$, a member of the
corresponding sequence can be chosen closer to the endpoint, giving
the required bound for that parameter. This one set therefore gives
\eqref{eq:excursion-sum-exponent} and all the stated bounds
simultaneously.
\end{proof}

\begin{proposition}\label{prop:directional-excursion-sums}
For $F=\widehat{\mathcal T}_s$ and $\nu=\nu_{s,p}$, put
\[
S_k^-=\sum_{j=0}^{k-1}\tau_-\circ F^j,
\qquad
S_k^+=\sum_{j=0}^{k-1}\tau_+\circ F^j.
\]
Then, on one full-$\nu_{s,p}$-measure set,
\begin{equation}\label{eq:directional-excursion-sums}
S_k^-=k^{s+o(1)},
\qquad
S_k^+=k^{8+o(1)}.
\end{equation}
\end{proposition}
\begin{proof}
By \eqref{eq:stationary-tail-comparison}, the tails are $\asymp_p n^{-1/s}$ and $\asymp_p n^{-1/8}$. Both excursion lengths are constant on return atoms. Proposition~\ref{prop:minor} gives conditional minorization with $c_0=e^{-4K_s}$; applying Lemma~\ref{lem:sum-exponent} with $b=s$ to $\tau_-$ and with $b=8$ to $\tau_+$ gives the two estimates on one common full-measure set.
\end{proof}

\section{Statistical properties}\label{sec:basin}

For the selection of $\delta_1$ it suffices to show that the time spent outside each fixed neighbourhood of $1$ is $o(N)$. Of the estimates in Proposition~\ref{prop:directional-excursion-sums} we need only an upper bound on $S_k^-$ and a lower bound on $S_k^+$ for this purpose. The latter limits the number of returns possible by time $N$, while the former bounds the contribution of the negative excursions, including any unfinished one.

To obtain the exact exponent we also need a lower bound on the number of completed returns and on the time spent in their negative excursions. The first of these follows from the upper bounds for both excursion sums, the second from the lower bound for $S_k^-$.

For an induced state $z\in Y\times\Omega$, write
\begin{equation}\label{eq:clock}
T_k(z)
=\sum_{j=0}^{k-1}R(F^jz)
=k+S_k^-(z)+S_k^+(z),
\qquad
\mathcal N(N,z)=\max\{k:T_k(z)\leq N\},
\end{equation}
where $F=\widehat{\mathcal T}_s$.

\begin{proposition}\label{prop:clocklog}
For $\nu_{s,p}$-almost every induced state $z$,
\begin{equation}\label{eq:clocklog}
T_k(z)=k^{8+o(1)},
\qquad
\mathcal N(N,z)=N^{1/8+o(1)}.
\end{equation}
\end{proposition}
\begin{proof}
Work on the common full-measure set of Proposition~\ref{prop:directional-excursion-sums}. Given $\eta>0$, apply Proposition~\ref{prop:directional-excursion-sums} with exponent tolerance $\eta/2$. For all sufficiently large $k$,
\[
S_k^-\leq k^{s+\eta/2},
\qquad
S_k^+\leq k^{8+\eta/2},
\qquad
S_k^+\geq k^{8-\eta}.
\]
Since $s<8$, the upper bound for $S_k^-$ is absorbed by that for $S_k^+$. Together with the elementary bound $k\leq k^{8+\eta/2}$, the two upper excursion-sum estimates give $T_k\leq3k^{8+\eta/2}\leq k^{8+\eta}$ for all sufficiently large $k$. Since $T_k\geq S_k^+$, the lower excursion-sum estimate gives $T_k\geq k^{8-\eta}$. Thus $T_k=k^{8+o(1)}$.

Since every return time is at least one, $T_k$ is strictly increasing and tends to infinity. Put $K=\mathcal N(N,z)$. Then
\[
T_K\leq N<T_{K+1}.
\]
For each sufficiently small $\eta>0$, the lower clock estimate gives
$K\leq N^{1/(8-\eta)}$, while the upper clock estimate gives
$K+1>N^{1/(8+\eta)}$.
Since $K\to\infty$, taking logarithms and then letting $\eta\downarrow0$ proves
$\mathcal N(N,z)=N^{1/8+o(1)}$.
\end{proof}

An observation time $N$ may fall well inside an excursion. For the lower occupation bound we can ignore the unfinished cycle altogether. For the upper bound we count its entire negative excursion, if there is one. The remaining error is bounded by a constant per cycle, since away from an indifferent fixed point the distance from it increases by a uniformly positive amount at each endpoint step.

\begin{lemma}\label{lem:occupation-sandwich}
For every induced state with finite returns, every integer $N\geq1$, and every $0<\xi<2$, let
\[
Q_\xi(N;z)
=\#\{0\leq j<N:x_j\notin(1-\xi,1]\}.
\]
There are finite constants $H_\xi^-,H_\xi^+$, depending only on $\xi$ and the finite map family, such that
\begin{equation}\label{eq:occupation-sandwich}
S^-_{\mathcal N(N,z)}(z)
-H_\xi^-\mathcal N(N,z)
\leq Q_\xi(N;z)
\leq
S^-_{\mathcal N(N,z)+1}(z)
+H_\xi^+\bigl(\mathcal N(N,z)+1\bigr).
\end{equation}
In particular, $H_\xi^-=0$ for $0<\xi\leq5/4$.
\end{lemma}
\begin{proof}
Put $K=\mathcal N(N,z)$. We first control negative excursions. During such an excursion the spatial observations have the form $x=-1+u$, with $0<u<U$, and the endpoint coordinate increases under the maps $E_{-,i}$. The negative-excursion endpoint observations can lie inside $(1-\xi,1]$ only when $u>2-\xi$. If $0<\xi\leq5/4$, then $2-\xi\geq U$, so none of them does; set $H_{\xi,\mathrm{end}}^-=0$. If $5/4<\xi<2$, put $u_\xi:=2-\xi\in(0,U)$ and define
\[
d_{-,u_\xi}
=\min_{i\in\{A,B\}}\min_{u\in[u_\xi,U]}
\bigl(E_{-,i}(u)-u\bigr)>0,
\qquad
H_{\xi,\mathrm{end}}^-
=1+\left\lceil\dfrac{U-u_\xi}{d_{-,u_\xi}}\right\rceil.
\]
Once the coordinate exceeds $u_\xi$, each subsequent endpoint step before return increases it by at least $d_{-,u_\xi}$. Thus at most $H_{\xi,\mathrm{end}}^-$ observations of a negative excursion lie inside $(1-\xi,1]$. Put $H_\xi^-=H_{\xi,\mathrm{end}}^-$. Since $S_K^-$ already excludes the base observation of each cycle, we may omit these observations in a lower bound. Summing over the $K$ completed cycles gives
\[
Q_\xi(N;z)\geq S_K^-(z)-H_\xi^-K.
\]

For the upper bound, consider positive excursions. Write $u=1-x\in(0,U)$. If $0<\xi<U$, an endpoint observation is exceptional only when $u\geq\xi$. Set
\[
d_{+,\xi}
=\min_{i\in\{A,B\}}\min_{u\in[\xi,U]}
\bigl(E_{+,i}(u)-u\bigr)>0.
\]
The number of positive-excursion observations with $u\geq\xi$ is at most
$1+\lceil(U-\xi)/d_{+,\xi}\rceil$, uniformly over the excursion word and its length. If $U\leq\xi<2$, no positive-excursion observation is exceptional. In addition, the base observation in each return cycle contributes at most one exceptional observation. We may therefore choose
\[
H_\xi^+
=
\begin{cases}
2+\left\lceil\dfrac{U-\xi}{d_{+,\xi}}\right\rceil,&0<\xi<U,\\[2mm]
1,&U\leq\xi<2.
\end{cases}
\]

There are $K$ completed cycles and at most one incomplete cycle. The negative excursion in the incomplete cycle contributes no more than its eventual full length, which is included in $S^-_{K+1}$. The incomplete positive excursion satisfies the same uniform bound used for a completed positive excursion. Consequently,
\[
Q_\xi(N;z)\leq S^-_{K+1}(z)+H_\xi^+(K+1).
\]
Together with the lower estimate this proves \eqref{eq:occupation-sandwich} for every physical observation time, including an unfinished cycle.
\end{proof}

\subsection{The occupation exponent}

Work on the common full-$\nu_{s,p}$-measure set on which Proposition~\ref{prop:directional-excursion-sums} and Proposition~\ref{prop:clocklog} hold, and put $K=\mathcal N(N,z)$.

\noindent\emph{Lower bound.} Choose $0<\eta<s-1$. The lower excursion-sum estimate and the lower side of \eqref{eq:occupation-sandwich} give
\[
Q_\xi(N;z)\geq S_K^--H_\xi^-K\geq(1-o(1))K^{s-\eta}.
\]
The upper return-clock estimate gives $K+1>N^{1/(8+\eta')}$ for every fixed $\eta'>0$ and all sufficiently large $N$, so $K\geq\frac12N^{1/(8+\eta')}$ eventually. Hence
\[
\liminf_{N\to\infty}\frac{\log Q_\xi(N;z)}{\log N}
\geq\frac{s-\eta}{8+\eta'}.
\]

\noindent\emph{Upper bound.} Fix $\eta>0$ and $0<\eta'<8$. The upper excursion-sum estimate and the upper side of \eqref{eq:occupation-sandwich} give
\[
Q_\xi(N;z)\leq S_{K+1}^-+H_\xi^+(K+1)
\leq 2(K+1)^{s+\eta}
\]
eventually, since $s>1$. The lower return-clock estimate gives $K\leq N^{1/(8-\eta')}$, and therefore
\[
\limsup_{N\to\infty}\frac{\log Q_\xi(N;z)}{\log N}
\leq\frac{s+\eta}{8-\eta'}.
\]
Letting $\eta,\eta'\downarrow0$ proves
\begin{equation}\label{eq:occupation-exponent}
Q_\xi(N;z)=N^{s/8+o(1)}.
\end{equation}

The bounds in \eqref{eq:occupation-sandwich} are deterministic, while Propositions~\ref{prop:directional-excursion-sums} and \ref{prop:clocklog} hold on a common full-measure set independent of $\xi$. It follows that \eqref{eq:occupation-exponent} holds for every $0<\xi<2$ on that same set.

\subsection{Integrability of the accumulated distance}

To estimate the error in replacing each observation by the nearer endpoint, we sum the distances of the iterates from their respective endpoints. For a Lipschitz observable $\varphi$ the error at $x_j$ is at most $\operatorname{Lip}(\varphi)(1-|x_j|)$. We assign $0$ to $-1$, so that exactly $Q_1(N)$ observations are assigned to $-1$.

Both excursion lengths have infinite mean by \eqref{eq:stationary-tail-comparison}, since $1/s<1$ and $1/8<1$. During a long excursion, however, most observations are very close to the corresponding fixed point. In fact the sum of the distances to the nearer endpoint over a return cycle has finite mean. To see this we estimate the increase of the logarithm of the distance at each step.

\begin{lemma}\label{lem:cycle-distance}
Let $d(x)=1-|x|$. For $z=(x,\omega)\in Y\times\Omega$, define the total distance from the endpoints during one return cycle by
\[
\D(z)=\sum_{j=0}^{R(z)-1}d(x_j).
\]
Then $\D\in L^1(\nu_{s,p})$.
\end{lemma}
\begin{proof}
The base observation contributes at most one. Consider an excursion towards $\varepsilon\in\{-,+\}$, with entrance symbol $i_0$, entrance distance $u_0$, and subsequent endpoint distances $u_j$. Let $m=\min\{j\geq1:u_j\geq U\}$. The excursion contributes $\sum_{j<m}u_j$.

For the fastest symbol $i_\varepsilon^*$, the neutral exponent is $1$ and its profile satisfies $w_{\varepsilon,i_\varepsilon^*}\geq c$. Hence
\[
E_{\varepsilon,i_\varepsilon^*}(u)\geq u(1+cu),
\qquad
\log\frac{E_{\varepsilon,i_\varepsilon^*}(u)}u
\geq\log(1+cu)\geq b_0u,
\quad b_0=\frac{c}{1+cU}.
\]
The other symbol gives a nonnegative logarithmic increment. Since $\{j<m\}$ and $u_j$ are determined before the next symbol is chosen, the probability of the fastest symbol at that step is $\pi_-=p$ for $\varepsilon=-$ and $\pi_+=q$ for $\varepsilon=+$. Conditioning on the entrance point and symbol, and writing $\mathbb E_0$ for expectation over the remaining symbols, we obtain
\[
b_0\pi_\varepsilon\,\mathbb E_0\!\sum_{j<m}u_j
\leq\mathbb E_0\!\sum_{j<m}\log\frac{u_{j+1}}{u_j}
=\mathbb E_0\log\frac{u_m}{u_0}
\leq\log\frac{V}{u_0}.
\]
Here $u_m\leq V$, since $u_{m-1}<U$ and every endpoint map sends $U$ to $V$. Also $u_0=U(|x|/a)^\kappa$ for some $\kappa\leq8$, so $\log(V/u_0)$ is integrable over the base. The density $h_{s,p}$ is bounded, and $\pi_\varepsilon>0$. Integrating over the entrance point and symbol proves that the excursion contribution has finite $\nu_{s,p}$-mean. Thus $\D\in L^1(\nu_{s,p})$.
\end{proof}

\subsection{Transfer to arbitrary initial points}

To transfer the conclusions from $Y$ to $I$ we must check that almost every orbit reaches $Y$ and that the point of first entrance avoids the exceptional set on the base almost surely. For the latter assertion we use nonsingularity of the original skew product.

\begin{lemma}\label{lem:entrance}
For $m_I\otimes\mathbb P_p$-almost every initial state, the first entrance time
\[
J(x,\omega)=\inf\{n\geq0:f_\omega^n(x)\in Y\}
\]
is finite.
\end{lemma}
\begin{proof}
Every $x\in I\setminus Y$ lies in one of the endpoint regions $[-1,-a)$ or $(a,1]$. If $x\in[-1,-a)$ and $x\neq-1$, put $u_0=1+x\in(0,U)$. Until the orbit enters $Y$, its endpoint coordinate evolves by
$u_{j+1}=E_{-,\omega_j}(u_j)>u_j$. For this fixed $u_0$, the finite family has a positive common increment
\[
d_{u_0}
=\min_{i\in\{A,B\}}\min_{u\in[u_0,U]}
(E_{-,i}(u)-u)>0.
\]
Thus the orbit reaches or crosses $U$ in finitely many steps and enters $Y$. For $x\in(a,1)$ the same argument applies to $u_0=1-x$ and the maps $E_{+,i}$. Points initially in $Y$ have entrance time zero. This covers every point except the endpoints and a countable set of branch-boundary preimages.
\end{proof}

\begin{lemma}\label{lem:skew-nonsing}
For every $n\geq0$ and every measurable $B\subset I\times\Omega$,
\[
(m_I\otimes\mathbb P_p)(B)=0
\quad\Longrightarrow\quad
(m_I\otimes\mathbb P_p)(\mathcal T_s^{-n}B)=0.
\]
Thus the original skew product $\mathcal T_s$ is nonsingular with respect to $m_I\otimes\mathbb P_p$.
\end{lemma}
\begin{proof}
Fix a finite word $\mathbf i=(i_0,\ldots,i_{n-1})\in\{A,B\}^n$, and write
$f_{\mathbf i}^{n}=f_{i_{n-1}}\circ\cdots\circ f_{i_0}$ and
$P_{\mathbf i}=\prod_{j=0}^{n-1}\pi_{i_j}$. Each constituent map has two piecewise-$C^2$ strictly increasing branches on $(-1,0)$ and $(0,1)$, with strictly positive derivative at every interior point. For a fixed finite word, the composition $f_{\mathbf i}^{n}$ is therefore a $C^1$ local diffeomorphism away from the finite set of pullbacks of branch boundaries. On each remaining branch, cover the domain by countably many compact intervals on which the derivative is bounded away from zero. The inverse on each such interval is Lipschitz, so the preimage of a Lebesgue-null set is null. The discarded finite set is also null. Hence, for every Lebesgue-null $E\subset I$,
\begin{equation}\label{eq:fixedword-null}
m_I\bigl((f_{\mathbf i}^{n})^{-1}E\bigr)=0.
\end{equation}

For $\eta\in\Omega$, let $B_\eta=\{y\in I:(y,\eta)\in B\}$. By Fubini's theorem, $m_I(B_\eta)=0$ for $\mathbb P_p$-almost every $\eta$. On the prefix cylinder $[\mathbf i]$, write $\omega=(\mathbf i,\eta)$. The Bernoulli suffix $\eta$ is independent of the fixed prefix and has law $\mathbb P_p$, while
\[
\mathcal T_s^n(x,(\mathbf i,\eta))=(f_{\mathbf i}^{n}(x),\eta).
\]
Finite-prefix conditioning, Tonelli's theorem and \eqref{eq:fixedword-null} therefore give
\[
\begin{aligned}
(m_I\otimes\mathbb P_p)(\mathcal T_s^{-n}B)
&=\sum_{\mathbf i\in\{A,B\}^n}P_{\mathbf i}
\int_\Omega m_I\bigl((f_{\mathbf i}^{n})^{-1}B_\eta\bigr)
\,d\mathbb P_p(\eta)\\
&=0.
\end{aligned}
\]
The case $n=0$ is immediate.
\end{proof}

Choose $G_0\subset Y\times\Omega$ to be a common full-$\nu_{s,p}$-measure set on which Propositions~\ref{prop:directional-excursion-sums} and~\ref{prop:clocklog} hold, the Birkhoff averages of $\D$ converge to $\mathbb E_{\nu_{s,p}}(\D\mid\mathcal I_F)$, and $\D(F^n z)/n\to0$. The last property follows from $\D\in L^1(\nu_{s,p})$, invariance and Borel--Cantelli. The deterministic bounds in Lemma~\ref{lem:occupation-sandwich} then give the occupation law simultaneously for every $0<\xi<2$ on $G_0$. Since $\nu_{s,p}$ and $M_p$ are equivalent, $G_0$ also has full $M_p$ measure.

Let $J(z)$ be the first entrance time into $Y$ from Lemma~\ref{lem:entrance}, and define
\[
E_{s,p}=\{z\in I\times\Omega:J(z)<\infty,\ \mathcal T_s^{J(z)}z\in G_0\}.
\]

\begin{proof}[Proof of Theorem~\ref{thm:random-selection}]
Put $B=(Y\times\Omega)\setminus G_0$. It is null for $m_I\times\mathbb P_p$ on the base. By Lemma~\ref{lem:skew-nonsing}, every $\mathcal T_s^{-n}B$ is null, and hence so is their countable union. Lemma~\ref{lem:entrance} gives finite entrance into $Y$ for almost every initial state. Thus $E_{s,p}$ has full $m_I\times\mathbb P_p$ measure.

For $z=(x,\omega)\in E_{s,p}$, let $J=J(z)$ and $z'=\mathcal T_s^Jz\in G_0$. Since the occupation exponent is $s/8<1$, we have $Q_\xi(N;z')/N\to0$ for every $0<\xi<2$. Uniform continuity of a continuous test function then gives spatial empirical convergence to $\delta_1$ along the orbit of $z'$, and hence along the orbit of $z$ after restoring the finite initial segment. For every $0<\xi<2$ and $N>J$,
\[
Q_\xi(N-J;z')\leq Q_\xi(N;z)\leq J+Q_\xi(N-J;z').
\]
The finite prefix does not change the logarithmic occupation exponent. This proves the convergence and occupation assertions of the theorem. If another probability measure had a basin of positive $m_I\times\mathbb P_p$ measure, that basin would meet $E_{s,p}$. On the intersection, the empirical measures converge to $\delta_1$, so the other measure must equal $\delta_1$. Thus $\delta_1$ is the unique spatial physical measure, and the proof is complete.
\end{proof}

\subsection{Approximation of Birkhoff sums}

We can now compare the cost of replacing each observation by the nearer endpoint with the number of observations outside $(1-\xi,1]$. The accumulated distance has the same order as the number of returns, $N^{1/8+o(1)}$, whereas $Q_\xi(N)=N^{s/8+o(1)}$. Since $s>1$, even on the smaller scale of $Q_\xi(N)$ the error in the Birkhoff sum of a Lipschitz observable is negligible.

\begin{proposition}\label{prop:endpoint-approx}
For $z=(x,\omega)\in E_{s,p}$, put
\[
\D_N(z)=\sum_{j=0}^{N-1}(1-|x_j|).
\]
Then $\D_N\asymp_{x,\omega}K_N=N^{1/8+o(1)}$, where $K_N$ is the number of completed return cycles after the first entrance into $Y$. Moreover, for every Lipschitz function $\varphi:I\to\mathbb R$,
\begin{equation}\label{eq:lipschitz-endpoint-expansion}
\left|\frac1N\sum_{j=0}^{N-1}\varphi(x_j)-\varphi(1)
-\frac{Q_1(N)}N\bigl(\varphi(-1)-\varphi(1)\bigr)\right|
\leq\operatorname{Lip}(\varphi)\frac{\D_N}{N}.
\end{equation}
On the same set, simultaneously for all $0<\xi,\eta<2$,
\[
\frac{Q_\xi(N)}{Q_\eta(N)}\longrightarrow1.
\]
\end{proposition}
\begin{proof}
Let $J=J(x,\omega)$, $z'=\mathcal T_s^J(x,\omega)\in G_0$, and $K_N=\mathcal N(N-J,z')$. The contribution of the unfinished cycle is at most $\D(F^{K_N}z')$, and hence
\[
\D_J(z)+\sum_{k=0}^{K_N-1}\D(F^kz')\leq\D_N(z)\leq\D_J(z)+\sum_{k=0}^{K_N}\D(F^kz').
\]
Since $K_N\to\infty$, Birkhoff's theorem and the defining properties of $G_0$ give
\[
\frac{\D_N(z)}{K_N}\longrightarrow
\mathbb E_{\nu_{s,p}}(\D\mid\mathcal I_F)(z').
\]
The limit is finite and at least $1-a$, because every return cycle contains its base observation. In particular, $\D_N\asymp_{x,\omega}K_N$. Proposition~\ref{prop:clocklog} gives $K_N=N^{1/8+o(1)}$.

Assign each observation $x_j\leq0$ to $-1$ and each $x_j>0$ to $1$. The resulting endpoint mass at $-1$ is $Q_1(N)/N$, and the distance from $x_j$ to its assigned endpoint is $1-|x_j|$. The Lipschitz estimate \eqref{eq:lipschitz-endpoint-expansion} follows. Since $Q_1(N)=N^{s/8+o(1)}$ and $s>1$, we have $\D_N=o(Q_1(N))$.

For every $0<\xi<2$, the counts $Q_\xi(N)$ and $Q_1(N)$ differ only at observations whose distance from the nearer endpoint is at least $\min\{\xi,2-\xi\}$. Therefore
\[
|Q_\xi(N)-Q_1(N)|\leq\frac{\D_N}{\min\{\xi,2-\xi\}}.
\]
It follows that $Q_\xi(N)/Q_1(N)\to1$ for every $\xi$, and hence $Q_\xi(N)/Q_\eta(N)\to1$ for every pair $\xi,\eta$ on the same full-measure set.
\end{proof}

\begin{proof}[Proof of Theorem~\ref{thm:birkhoff-approximation}]
Fix $(x,\omega)\in E_{s,p}$. By Theorem~\ref{thm:random-selection}, $Q_\xi(N)\to\infty$ for every $0<\xi<2$, so $\widetilde\mu_N^\xi$ is defined for all sufficiently large $N$. Since $s>1$, Proposition~\ref{prop:endpoint-approx} gives $\D_N=o(Q_\xi(N))$.

For any $\delta>0$, each observation in $[-1+\delta,1-\xi]$ has distance at least $\min\{\delta,\xi\}$ from the nearer endpoint. Thus
\[
\widetilde\mu_N^\xi([-1+\delta,1])
\leq\frac{\D_N}{Q_\xi(N)\min\{\delta,\xi\}}\longrightarrow0,
\]
which proves $\widetilde\mu_N^\xi\weakstar\delta_{-1}$.

For a Lipschitz observable $\varphi$, multiplying \eqref{eq:lipschitz-endpoint-expansion} by $N/Q_\xi(N)$ gives
\[
\left|\frac1{Q_\xi(N)}\sum_{j=0}^{N-1}\bigl(\varphi(x_j)-\varphi(1)\bigr)
-\frac{Q_1(N)}{Q_\xi(N)}\bigl(\varphi(-1)-\varphi(1)\bigr)\right|
\leq\operatorname{Lip}(\varphi)\frac{\D_N}{Q_\xi(N)}.
\]
The right-hand side tends to zero and $Q_1(N)/Q_\xi(N)\to1$ by Proposition~\ref{prop:endpoint-approx}. This proves the second limit. Neither argument requires any further restriction on $(x,\omega)$.
\end{proof}
\bibliographystyle{alpha}
\bibliography{references}
\end{document}